\documentclass[11pt]{amsart}

\usepackage{amsmath,amssymb,amsthm}
\usepackage{enumitem}
\usepackage{tikz-cd}
\usepackage[colorlinks=true,linkcolor=blue,citecolor=blue,urlcolor=blue]{hyperref}
\usepackage{geometry}
\theoremstyle{plain}
\newtheorem{theorem}{Theorem}[section]
\newtheorem{proposition}[theorem]{Proposition}
\newtheorem{lemma}[theorem]{Lemma}
\newtheorem{corollary}[theorem]{Corollary}

\theoremstyle{definition}
\newtheorem{definition}[theorem]{Definition}
\newtheorem{example}[theorem]{Example}
\newtheorem{remark}[theorem]{Remark}
\newtheorem{question}[theorem]{Question}
\newtheorem{problem}[theorem]{Problem}

\DeclareMathOperator{\gldim}{gl.dim}
\DeclareMathOperator{\findim}{fin.dim}
\DeclareMathOperator{\pd}{pd}
\DeclareMathOperator{\rad}{rad}
\DeclareMathOperator{\Hom}{Hom}

\DeclareMathOperator{\Tor}{Tor}

\title[Global and finitistic dimensions of pinched gentle algebras]{Global and finitistic dimensions of pinched gentle algebras}

\author{Shantanu Sardar}
\address{Department of Mathematics and Statistics, Shaanxi Normal University, Xi'an,  China}
\email{shantanusardar17@gmail.com}

\subjclass[2020]{16G30, 16E10, 16S70, 16G20}
\keywords{Pinched gentle algebra, global dimension, finitistic dimension, conical singularity, surface model}

\date{\today}

\providecommand{\Tor}{\operatorname{Tor}}

\begin{document}

\begin{abstract}
Pinched gentle algebras, introduced by Bodin, arise from graded marked surfaces with conical singularities. They are in general infinite-dimensional. We study the global and finitistic dimensions of a connected pinched gentle algebra $\Lambda$ having at least one pinched vertex, with underlying gentle algebra $\Lambda^g$. We assume that no arrow
of $\Lambda^g$ starts at a pinched vertex, and that the characteristic of the ground field is different from $2$ when there is a pinched cycle of length at least two. We prove that $\Lambda$ has finite global dimension if and only if
$\Lambda^g$ does. In this case, if $d=\operatorname{gl.dim}\Lambda^g$, then
$\operatorname{gl.dim}\Lambda=d+1$ when $d\geq 1$ and some path of relations of length $d$ ends at a pinched vertex, and
$\operatorname{gl.dim}\Lambda=\max\{1,d\}$ otherwise. We also show that the
finitistic dimension of $\Lambda$ is always finite, takes the same value on
finitely generated and on arbitrary right modules, and is given by an
explicit combinatorial formula in terms of relation paths. Both dimensions
can be computed from the bound quiver in linear time. Finally, we discuss the
geometric meaning of these results and illustrate them with examples.
\end{abstract}

\maketitle

\section{Introduction}
\subsection{Context and motivation}
The global dimension and the finitistic dimension are two of the most classical
homological invariants of an associative algebra. For a Noetherian ring
$\Lambda$, the global dimension $\gldim\Lambda$ is the supremum of the projective
dimensions of the finitely generated right $\Lambda$-modules, and the finitistic
dimension $\findim\Lambda$ is the supremum of the projective dimensions of those
finitely generated right modules whose projective dimension is finite. Clearly
$\findim\Lambda\le\gldim\Lambda$, with equality if $\gldim\Lambda<\infty$. The
Finitistic Dimension Conjecture asserts that $\findim\Lambda<\infty$ for every
finite-dimensional algebra; it is known in many cases but open in general.

Gentle algebras occupy a central position in representation theory. Recall that
a finite-dimensional algebra $\kappa Q/I$, with $I$ admissible, is \emph{gentle}
if every vertex of $Q$ is the source of at most two arrows and the target of at
most two arrows; $I$ is generated by paths of length two; and for every arrow
$a$ there is at most one arrow $b$ with $ab\in I$, at most one arrow $b$ with
$ab\notin I$, at most one arrow $c$ with $ca\in I$, and at most one arrow $c$
with $ca\notin I$. If $I$ is not required to be admissible, so that the algebra
may be infinite-dimensional, one speaks of a \emph{locally gentle} algebra.
Graded gentle algebras are described by graded marked surfaces with admissible
dissections \cite{HKK17,LP20,OPS25}; in particular, the perfect derived category
of a homologically smooth graded gentle algebra is equivalent to a partially
wrapped Fukaya category of the associated surface.

Bodin \cite{Bod26} introduced \emph{pinched gentle algebras}. They are obtained
from a gentle algebra $\Lambda^g$ by attaching \emph{pinched cycles} at a set
$Q_0^p$ of vertices. A pinched cycle of length one consists of a loop $\gamma_v$
at $v$, while a pinched cycle of length $n\ge2$ consists of vertices
$k\in\mathbb Z/n$, loops $\gamma_k$, and arrows $x_k\colon k\to k+1$ and
$y_k\colon k+1\to k$, subject to suitable relations. Writing paths from left to
right, arrows $\alpha_v,\beta_v$ of $\Lambda^g$ ending at a pinched vertex $v$
satisfy
\[
\alpha_v\gamma_v=\alpha_v,\qquad \beta_v\gamma_v=-\beta_v ,
\]
and, on a pinched cycle of length at least two, their composites with the arrows
$x_k$ and $y_k$ vanish. In \cite{Bod26}, such algebras are related to surfaces
with conical singularities, obtained by contracting disjoint simple closed
curves of winding number zero. Pinched gentle algebras with
$Q_0^p\neq\varnothing$ are infinite-dimensional.

Throughout our main results, $\Lambda$ is connected, $\Lambda^g$ is
finite-dimensional, $Q_0^p\neq\varnothing$, and
$\operatorname{char}\kappa\neq2$ if some pinched cycle has length at least two.
We also assume:

\smallskip
\noindent\textbf{Hypothesis A.} No arrow of $\Lambda^g$ starts at a vertex of
$Q_0^p$.
\smallskip

The aim of this paper is to compute the global and finitistic dimensions of a
pinched gentle algebra $\Lambda$ in terms of the underlying gentle algebra
$\Lambda^g$. The syzygy-quiver formulas of \cite{PapI} concern
finite-dimensional special biserial algebras and therefore do not apply
directly. Instead, we use a triangular matrix description of $\Lambda$, in which
each pinched cycle contributes a hereditary Noetherian algebra.

\subsection{Main results}
\begin{theorem}\label{thm:infinite}
The algebra $\Lambda$ is left and right Noetherian. Moreover, for every
$v\in Q_0^p$ the elements $e_v,\gamma_v,\gamma_v^2,\ldots$ are linearly
independent; in particular, $\Lambda$ is infinite-dimensional.
\end{theorem}

A \emph{path of relations} is a path $a_1a_2\cdots a_m$, $m\ge1$, of arrows of
$\Lambda^g$ such that each $a_ia_{i+1}$ is a relation of $\Lambda^g$; its
\emph{length} is $m$.

\begin{theorem}\label{thm:gldim}
Let $d=\gldim\Lambda^g$. Then $\gldim\Lambda<\infty$ if and only if $d<\infty$.
In this case,
\[
\gldim\Lambda=
\begin{cases}
d+1 & \text{if $d\ge1$ and some path of relations of length $d$ ends in $Q_0^p$,}\\
\max\{1,d\} & \text{otherwise.}
\end{cases}
\]
\end{theorem}

Thus, for $d\ge1$, pinching raises the global dimension by at most one, however
many pinched vertices there are.

Let $A_0$ be the set of arrows $a$ of $\Lambda^g$ for which there is no arrow $b$
with $ba$ a relation. For $a\in A_0$, there is a unique longest path of relations
starting with $a$. Let $n_a$ be its length, and let $\tau_a=1$ if it ends in
$Q_0^p$ and $\tau_a=0$ otherwise.

\begin{theorem}\label{thm:findim}
The finitistic dimension of $\Lambda$ is finite and equals
\[
\findim\Lambda=\max\bigl(\{1\}\cup\{n_a+\tau_a : a\in A_0\}\bigr).
\]
The same value is obtained if one takes the supremum over all right
$\Lambda$-modules of finite projective dimension.
\end{theorem}

In particular, $\findim\Lambda$ is finite even when $\gldim\Lambda$ is not, and
both dimensions can be computed from the bound quiver in linear time
(Corollary~\ref{cor:algorithm}).

Finally, suppose that all pinched cycles have length one and that both
$\alpha_v$ and $\beta_v$ exist for every $v\in Q_0^p$. Let $\Lambda'$ be obtained
by replacing each such $v$ by two vertices $v_\alpha,v_\beta$, where $\alpha_v$
ends at $v_\alpha$ and $\beta_v$ ends at $v_\beta$, with loops
$\gamma_\alpha$ at $v_\alpha$ and $\gamma_\beta$ at $v_\beta$ satisfying
$\alpha_v\gamma_\alpha=0=\beta_v\gamma_\beta$. Then $\Lambda'$ is a locally
gentle algebra.

\begin{theorem}\label{thm:splitting}
Under these assumptions, $\gldim\Lambda=\gldim\Lambda'$.
\end{theorem}

\begin{remark}
If $\alpha_v$ and $\beta_v$ both exist, then the three arrows
$\alpha_v,\beta_v,\gamma_v$ end at $v$. Hence the defining presentation of
$\Lambda$ is not a special biserial presentation.
\end{remark}

\subsection{Contents of sections}
In Section~\ref{sec:fundamentals} we define pinched gentle algebras, describe the
algebra of a pinched cycle, and obtain the triangular matrix description of
$\Lambda$, proving Theorem~\ref{thm:infinite}. In Section~\ref{sec:resolutions}
we study simple modules and projective resolutions. Theorem~\ref{thm:gldim} is
proved in Section~\ref{sec:gldim}, and Theorem~\ref{thm:findim} in
Section~\ref{sec:findim}. In Section~\ref{sec:geometric} we discuss the surface
model and prove Theorem~\ref{thm:splitting}. Section~\ref{sec:beyond} discusses
related classes of algebras, Section~\ref{sec:examples} contains examples, and
Section~\ref{sec:future} lists open problems.

\section{Fundamentals of pinched gentle algebras}\label{sec:fundamentals}

In this section we fix our conventions, recall gentle algebras and their surface
models, and define pinched gentle algebras. We then describe the algebra of a
pinched cycle and obtain a triangular matrix description of a pinched gentle
algebra, from which we deduce that it is Noetherian and infinite-dimensional.

\subsection{Bound quivers and path algebras}\label{subsec:boundquivers}

Throughout this paper, $\kappa$ is a field and $\Lambda$ is a $\kappa$-algebra. We use the \emph{standard left-to-right convention}: a product $\alpha\beta$ of two arrows $\alpha, \beta$ means first traverse $\alpha$, then traverse $\beta$. This is the precise convention utilized in the companion paper \cite{PapI}.

A quiver is a quadruple $Q = (Q_0, Q_1, s, t)$ where $Q_0$ is the set of vertices and $Q_1$ is the set of arrows, and where $s, t : Q_1 \to Q_0$ are the source and target functions. We always assume that $Q_0$ and $Q_1$ are finite. We use small roman letters $v, w$ (possibly with numerical subscripts) to denote vertices and small roman letters $a, b, c, d$ or Greek letters $\alpha, \beta, \gamma$ (possibly with numerical subscripts) to denote arrows.

A path in $Q$ of positive length is a finite sequence $a_1 a_2 \ldots a_n$ of elements of $Q_1$ with $n > 0$ such that $t(a_j) = s(a_{j+1})$ for each $1 \leq j < n$. In other words, the path traverses $a_1$ first, then $a_2$, and so on, terminating at $a_n$. The source of the path is $s(a_1)$ and its target is $t(a_n)$. In addition, there is a lazy path $e_v$ of length zero corresponding to each $v \in Q_0$.

The path algebra $\kappa Q$ is the $\kappa$-algebra whose underlying $\kappa$-vector space has as its basis the set of all paths in $Q$, and whose multiplication is induced by concatenation: for two paths $p$ and $q$, the product $pq$ is exactly the concatenation if $t(p) = s(q)$, and evaluates to zero otherwise.

An ideal $I$ of $\kappa Q$ is said to be \emph{admissible} if there is an integer $m \geq 2$ such that
\[
(\kappa Q^+)^m \subseteq I \subseteq (\kappa Q^+)^2,
\]
where $\kappa Q^+$ denotes the arrow ideal, i.e., the two-sided ideal generated by the arrows of $Q$. When $I$ is admissible, $\kappa Q/I$ is finite-dimensional. The presentations of
pinched gentle algebras in Section~\ref{subsec:pinched} are in general not
admissible.

We work with right modules, and $P_v=e_v\Lambda$ denotes the projective module
at a vertex $v$. For a pinched gentle algebra, the vertex simple module $S_u$
will be used only for vertices $u$ which are not pinched.

\subsection{Gentle algebras and their surface models}\label{subsec:gentle}

A relation on $Q$ is a finite $\kappa$-linear combination of paths sharing identical sources and targets. We denote by $\rho$ a set of relations and let $I = \langle \rho \rangle$ be the ideal generated by $\rho$ in $\kappa Q$. We fundamentally assume that no two paths within a single relation in $\rho$ are subpaths of one another.

\begin{definition}\label{def:specialbis}
A basic finite dimensional algebra $\Lambda = \kappa Q/\langle \rho \rangle$, with $\langle\rho\rangle$ admissible, is \emph{special biserial} if the following structural conditions are satisfied:
\begin{enumerate}[label=(SB\arabic*)]
\item Every vertex of $Q$ is the source of at most two arrows and the target of at most two arrows.
\item For every arrow $\alpha \in Q_1$, there is at most one arrow $\beta$ with $s(\beta) = t(\alpha)$ such that $\alpha\beta \notin \langle \rho \rangle$, and at most one arrow $\gamma$ with $t(\gamma) = s(\alpha)$ such that $\gamma\alpha \notin \langle \rho \rangle$.
\end{enumerate}
An arbitrary finite dimensional algebra is called special biserial if it is Morita equivalent to a basic special biserial algebra.
\end{definition}

\begin{definition}\label{def:string}
A special biserial algebra $\Lambda = \kappa Q/\langle \rho \rangle$ is a \emph{string algebra} if the ideal $\langle \rho \rangle$ is generated purely by paths.
\end{definition}

\begin{definition}\label{def:gentle}
A string algebra $\Lambda = \kappa Q/\langle \rho \rangle$ is a \emph{gentle algebra} if the following additional conditions formally hold:
\begin{enumerate}[label=(G\arabic*)]
\item The generating set $\rho$ consists entirely of paths of length two.
\item For every arrow $\alpha \in Q_1$, there is at most one arrow $\beta$ with $s(\beta) = t(\alpha)$ and $\alpha\beta \in \rho$, and at most one arrow $\gamma$ with $t(\gamma) = s(\alpha)$ and $\gamma\alpha \in \rho$.
\end{enumerate}
\end{definition}

We observe that these definitions dictate the strict inclusions:
\[
\text{gentle} \subsetneq \text{string} \subsetneq \text{special biserial} \subsetneq \text{biserial}.
\]
The strictness of these inclusions is explicitly exhibited in the companion paper \cite{PapI}, which constructs separating examples (e.g., the commutativity diamond and the Skowro\'nski--Waschb\"usch algebra) distinguishing each class.

Gentle algebras, and more generally locally gentle algebras, admit a surface
model \cite{BCS21,OPS25,PPP19}. One considers a compact oriented surface $S$,
possibly with boundary, with two kinds of marked points, $\circ$ and $\bullet$,
on the boundary (alternating on each marked boundary component) or in the
interior (punctures). An admissible dissection $\Delta$ is a collection of
pairwise non-crossing arcs with endpoints at $\circ$-points which cuts $S$ into
polygons, each containing exactly one $\bullet$-point, on its boundary or as a
puncture.

\begin{theorem}\label{thm:surface}
There is a bijection between isomorphism classes of locally gentle bound quivers
and homeomorphism classes of marked surfaces with admissible dissections.
\end{theorem}

The vertices of the quiver correspond to the arcs of $\Delta$, and the arrows to
the oriented angles between consecutive arcs at $\circ$-points. A composition of
two arrows is non-zero if the two angles are at the same endpoint of the middle
arc, and is a relation if they are consecutive angles of one polygon. The algebra
is finite-dimensional if and only if there is no $\circ$-puncture.

For a graded gentle algebra, the surface model carries essential additional data: a line field on the surface. The following theorem of Lekili and Polishchuk formalizes the deep connection to the derived category.

\begin{theorem}[{\cite[Theorem 3.11]{LP20}}]\label{thm:LP}
Let $\Lambda$ be a homologically smooth graded gentle algebra, and let $(S, M, \Delta, G)$ be the uniquely associated marked surface equipped with a graded admissible dissection. Then there is a line field $\eta(\Delta, G)$ on $S$ and an equivalence of triangulated categories
\[
per(\Lambda) \simeq \mathcal{W}(S, M, \eta(\Delta, G)),
\]
where $per(\Lambda)$ is the perfect derived category of $\Lambda$ and $\mathcal{W}(S, M, \eta(\Delta, G))$ is the partially wrapped Fukaya category of the graded marked surface.
\end{theorem}

\subsection{Pinched gentle algebras}\label{subsec:pinched}

\begin{definition}[Pinched gentle algebra]\label{def:pinched}
Let $\Lambda^g=\kappa Q^q/\langle\rho^q\rangle$ be a finite-dimensional gentle
algebra, and let $Q_0^p\subseteq Q^q_0$ be a set of vertices partitioned into
\emph{pinched cycles}. The vertices of a pinched cycle $C$ of length $n$ are
indexed by $k\in\mathbb Z/n$. The quiver $Q$ is obtained from $Q^q$ by adding, for
each such $C$, loops $\gamma_k$ at $k$ and, if $n\ge2$, arrows $x_k\colon k\to k+1$
and $y_k\colon k+1\to k$. We set $\Lambda=\kappa Q/\langle\rho^q\cup\rho^p\rangle$,
where $\rho^p$ is described below.

\smallskip
\noindent\emph{Cycles of length one.} Let $v$ be the vertex of $C$. There are
arrows $\alpha_v^-,\beta_v^-$ ending at $v$ and $\alpha_v^+,\beta_v^+$ starting
at $v$ (some of which may be absent) exhausting the arrows of $Q^q$ incident to
$v$, with $\alpha_v^-\beta_v^+,\beta_v^-\alpha_v^+\in\langle\rho^q\rangle$ and
with $\alpha_v^-\ne\beta_v^-$, $\alpha_v^+\ne\beta_v^+$ whenever these exist.
An identification $\alpha_v^-=\beta_v^+=c$ or $\beta_v^-=\alpha_v^+=c$ is allowed
only if $c^2\in\langle\rho^q\rangle$. The relations are
\[
\gamma_v\alpha_v^+=\alpha_v^+,\quad \gamma_v\beta_v^+=-\beta_v^+,\quad
\alpha_v^-\gamma_v=\alpha_v^-,\quad \beta_v^-\gamma_v=-\beta_v^-,
\]
omitting those which involve an absent arrow.

\smallskip
\noindent\emph{Cycles of length $n\ge2$.} We define these only when no arrow of
$Q^q$ starts at a vertex of $C$. At each vertex $k$ there are arrows $\alpha_k$,
$\beta_k$ of $Q^q$ ending at $k$ (possibly absent, and distinct if both exist) exhausting the arrows of $Q^q$
incident to $k$. The relations are:
\begin{enumerate}[label=(\alph*)]
\item $\gamma_kx_k=x_k\gamma_{k+1}$ and $\gamma_{k+1}y_k=y_k\gamma_k$;
\item $x_ky_k=\gamma_k^2-e_k$ and $y_kx_k=\gamma_{k+1}^2-e_{k+1}$;
\item for $i\ne k$, with $p^+_{ik}=x_ix_{i+1}\cdots x_{k-1}$ of length $a$ and
$p^-_{ik}=y_{i-1}y_{i-2}\cdots y_k$ of length $b=n-a$,
\[
p^+_{ik}(\gamma_k-e_k)^{b-1}=p^-_{ik}(\gamma_k+e_k)^{a-1};
\]
\item $\alpha_k\gamma_k=\alpha_k$, $\beta_k\gamma_k=-\beta_k$, and
$cx_k=0=cy_{k-1}$ for every arrow $c$ of $Q^q$ ending at $k$.
\end{enumerate}
The $\gamma_k$ are called \emph{pinched loops} and the elements of $Q_0^p$
\emph{pinched vertices}.
\end{definition}

\noindent\textbf{Standing assumptions.} From Section~\ref{subsec:infinite}
onwards, $Q$ is connected, $Q_0^p\ne\varnothing$, and we assume
\textbf{Hypothesis A}: no arrow of $Q^q$ starts at a vertex of $Q_0^p$. Moreover,
$\operatorname{char}\kappa\ne2$ if some pinched cycle has length at least two.
In cycles of length one we write $\alpha_v,\beta_v$ for $\alpha_v^-,\beta_v^-$.
This is the ungraded form of the algebras of \cite{Bod26}, with paths written
from left to right.

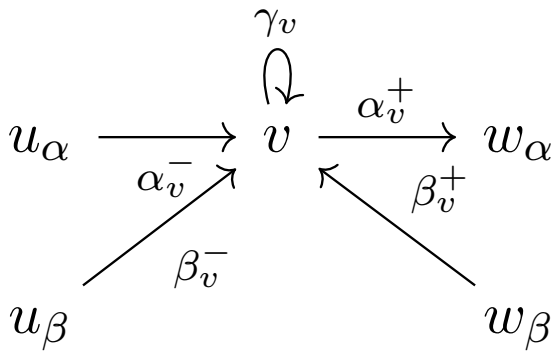
\begin{figure}[ht]
\centering
\begin{tikzcd}
u_\alpha \arrow[r, "\alpha_v^-"'] & v \arrow[r, "\alpha_v^+"] \arrow[loop above, "\gamma_v"] & w_\alpha \\
u_\beta \arrow[ur, "\beta_v^-"'] & & w_\beta \arrow[ul, "\beta_v^+"']
\end{tikzcd}
\caption{Local picture at a pinched cycle of length one: the pinched loop $\gamma_v$ and the four branch arrows, subject to $\gamma_v\alpha_v^+=\alpha_v^+$, $\gamma_v\beta_v^+=-\beta_v^+$, $\alpha_v^-\gamma_v=\alpha_v^-$, $\beta_v^-\gamma_v=-\beta_v^-$.}
\label{fig:pinchedvertex}
\end{figure}

\begin{remark}\label{rem:relations}
For cycles of length one, the relations say that $\gamma_v$ acts by left
multiplication as $+1$ on $\alpha_v^+$ and as $-1$ on $\beta_v^+$, and by right
multiplication as $+1$ on $\alpha_v^-$ and as $-1$ on $\beta_v^-$.
\end{remark}

\begin{remark}\label{rem:binomial}
The relations in $\rho^p$ are not all monomial, and for $n\ge2$ some of them
involve idempotents. Thus the given presentation of $\Lambda$ is in general not
that of a string algebra.
\end{remark}

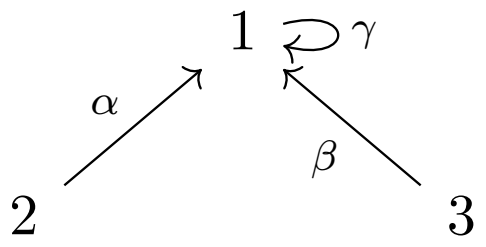
\begin{figure}[ht]
\centering
\begin{tikzcd}
& 1 \arrow[loop right, "\gamma"] & \\
2 \arrow[ur, "\alpha"] & & 3 \arrow[ul, "\beta"]
\end{tikzcd}
\caption{The quiver of the pinched cylinder of Example \ref{ex:pinchedcylinder}.}
\label{fig:pinchedcylinder}
\end{figure}

\begin{example}[Pinched cylinder]\label{ex:pinchedcylinder}
Let $Q$ be the quiver with vertices $1, 2, 3$ and arrows
\[
\alpha : 2 \to 1, \qquad \beta : 3 \to 1, \qquad \gamma : 1 \to 1.
\]
Let
\[
\Lambda := \kappa Q/\langle \alpha\gamma - \alpha, \ \beta\gamma + \beta \rangle.
\]
This presents a pinched gentle algebra with $Q_1^q = \{\alpha, \beta\}$, $Q_1^p = \{\gamma\}$, $Q_0^p = \{1\}$, and $\alpha_1^- = \alpha$, $\beta_1^- = \beta$, $\alpha_1^+ = \beta_1^+ = 0$. The quiver is displayed in Figure \ref{fig:pinchedcylinder}.
\end{example}

\begin{remark}\label{rem:gradingalgebra}
Give the arrows of $Q^q$ arbitrary integer degrees and the arrows
$\gamma_k,x_k,y_k$ degree $0$. All relations of Definition~\ref{def:pinched} are
then homogeneous, so $\Lambda$ is a graded algebra. The grading plays no role in
our results on ungraded modules.
\end{remark}

In the rest of this subsection all pinched cycles have length one, and
Hypothesis~A is \emph{not} assumed.

\begin{lemma}\label{lem:infinite}
For $v\in Q_0^p$, the elements $e_v,\gamma_v,\gamma_v^2,\dots$ are linearly
independent in $e_v\Lambda e_v$.
\end{lemma}
\begin{proof}
Let $J$ be the two-sided ideal of $\kappa Q$ generated by the arrows of $Q^q$.
Every relation in $\rho^q\cup\rho^p$ lies in $J$. A non-zero linear combination
of $e_v,\gamma_v,\gamma_v^2,\dots$ does not lie in $J$, so it is non-zero in
$\Lambda$.
\end{proof}
\begin{corollary}\label{cor:infinite}
If $Q_0^p\neq\varnothing$, then $\Lambda$ is infinite-dimensional.
\end{corollary}
\begin{proof}
This is immediate from Lemma~\ref{lem:infinite}.
\end{proof}
\begin{lemma}\label{lem:notsb}
Let $v\in Q_0^p$ and suppose that $\alpha_v^+,\beta_v^+$ both exist, or that
$\alpha_v^-,\beta_v^-$ both exist. Then $(Q,\rho^q\cup\rho^p)$ violates
\textup{(SB1)}. Moreover, $\Lambda$ is not special biserial.
\end{lemma}
\begin{proof}
The two branch arrows and $\gamma_v$ are three distinct arrows with the same
source in the first case, and the same target in the second. The last assertion
holds because $\Lambda$ is infinite-dimensional.
\end{proof}
\begin{example}\label{ex:notsb}
Let $Q^q$ have arrows $\alpha_v^-\colon u_1\to v$, $\beta_v^-\colon u_2\to v$,
$\alpha_v^+\colon v\to w_1$, $\beta_v^+\colon v\to w_2$, with
$\rho^q=\{\alpha_v^-\beta_v^+,\ \beta_v^-\alpha_v^+\}$, and attach a pinched
loop at $v$. Then both cases of Lemma~\ref{lem:notsb} occur.
\end{example}
\begin{proposition}\label{prop:notbiserial}
Let $v\in Q_0^p$, and let $\langle Q_1\rangle$ be the arrow ideal of $\Lambda$.
Then $e_v\langle Q_1\rangle$ is not a sum of two submodules each of which is
uniserial or zero. In particular, $\Lambda$ is not biserial with respect to the
arrow-ideal radical.
\end{proposition}
\begin{proof}
Let \(J\) be the two-sided ideal of \(\Lambda\) generated by the arrows of \(Q^q\).
In the length-one case every defining relation of \(\Lambda\) lies in the ideal
generated by these arrows, so
\[
e_v\Lambda/e_vJ\cong\kappa[t],\qquad t=\gamma_v.
\]
Let \(\pi\colon e_v\Lambda\to e_v\Lambda/e_vJ\) be the projection. Suppose that
\(e_v\langle Q_1\rangle=U+V\) as in the statement. Then
\[
t\kappa[t]=\pi(U)+\pi(V).
\]
The images \(\pi(U),\pi(V)\), being quotients of uniserial modules, are
uniserial or zero. But a non-zero ideal \((g)\) of \(\kappa[t]\) is not
uniserial, since it contains the incomparable ideals \((tg)\) and
\(((t-1)g)\). Hence \(\pi(U)=\pi(V)=0\), contradicting
\(\pi(e_v\langle Q_1\rangle)=t\kappa[t]\ne0\).
\end{proof}

\subsection{Structure of pinched gentle algebras}\label{subsec:infinite}

For a pinched cycle $C$ of length $n$, let $A_C$ be the algebra given by the
loops $\gamma_k$, the arrows $x_k,y_k$ and relations \textup{(a)--(c)} of
Definition~\ref{def:pinched} (so $A_C=\kappa[\gamma]$ if $n=1$). Let $\Gamma_n$
be the subalgebra of $M_n(\kappa[t])$, with indices $0,\dots,n-1$, of matrices
$(f_{ik})$ with $f_{ik}\in(t+1)$ for $i<k$ and $f_{ik}\in(t-1)$ for $i>k$.

\begin{lemma}\label{lem:cycle}
$A_C\cong\Gamma_n$.
\end{lemma}

\begin{proof}
The case $n=1$ is clear, so let $n\ge2$. Define $\varphi\colon A_C\to\Gamma_n$ by
$e_i\mapsto E_{ii}$, $\gamma_i\mapsto tE_{ii}$, and for $0\le i<n-1$
\[
x_i\mapsto(t+1)E_{i,i+1},\qquad y_i\mapsto(t-1)E_{i+1,i},
\]
while $x_{n-1}\mapsto(t-1)E_{n-1,0}$ and $y_{n-1}\mapsto(t+1)E_{0,n-1}$. The
relations \textup{(a)--(c)} are checked directly.

Let $i\ne k$ and $a,b$ be as in \textup{(c)}. Since
$\operatorname{char}\kappa\ne2$, there are $r,s\in\kappa[t]$ with
$r(t-1)^{b-1}+s(t+1)^{a-1}=1$. Put
$g_{ik}=p^-_{ik}r(\gamma_k)+p^+_{ik}s(\gamma_k)$. By \textup{(c)},
\[
g_{ik}(\gamma_k+e_k)^{a-1}=p^+_{ik},\qquad
g_{ik}(\gamma_k-e_k)^{b-1}=p^-_{ik}. \tag{$\ast$}
\]
In particular $g_{i,i+1}=x_i$ and $g_{i,i-1}=y_{i-1}$. Let
\[
V=\sum_{0\le i<n} e_i\kappa[\gamma_i]
  +\sum_{\substack{0\le i,k<n\\ i\ne k}} g_{ik}\kappa[\gamma_k].
\]
We show that $V$ is closed under right multiplication by arrows. This is clear
for loops, and for $e_i\kappa[\gamma_i]$ it follows from \textup{(a)} and the
formulas for $x_i,y_{i-1}$. By \textup{(a)} it remains to treat $g_{ik}x_k$ and
$g_{ik}y_{k-1}$. If $k+1=i$, then $g_{ik}x_k=y_{i-1}x_{i-1}=\gamma_i^2-e_i$.
If $k+1\ne i$, let
\[
w=g_{ik}x_k-g_{i,k+1}(\gamma_{k+1}+e_{k+1}).
\]
Using $(\ast)$, \textup{(a)}, \textup{(b)}, $p^+_{i,k+1}=p^+_{ik}x_k$ and
$p^-_{ik}=p^-_{i,k+1}y_k$, one finds
$w(\gamma_{k+1}+e_{k+1})^{a-1}=0=w(\gamma_{k+1}-e_{k+1})^{b-1}$. Since \(\operatorname{char}\kappa\ne2\), the polynomials
\((t+1)^{a-1}\) and \((t-1)^{b-1}\) are coprime in \(\kappa[t]\); hence \(w=0\). Similarly, $g_{i,i+1}y_i=\gamma_i^2-e_i$, and
$g_{ik}y_{k-1}=g_{i,k-1}(\gamma_{k-1}-e_{k-1})$ if $k-1\ne i$. Hence $V=A_C$.

Finally, $\varphi(g_{ik})$ equals $(t+1)E_{ik}$ if $i<k$ and $(t-1)E_{ik}$ if
$i>k$. Therefore $\varphi$ is surjective, and it maps the spanning set
$\{e_i\gamma_i^m,\ g_{ik}\gamma_k^m\}$ of $A_C$ to a linearly independent set.
So $\varphi$ is an isomorphism.
\end{proof}

\begin{corollary}\label{cor:hereditary}
$A_C$ is a hereditary Noetherian ring which is finitely generated as a module
over $\kappa[t]$, and it has no non-zero finite-dimensional projective modules.
\end{corollary}

\begin{proof}
Finite generation, and hence Noetherianity, is clear from Lemma~\ref{lem:cycle}.
For $n\ge2$, the localisations of $\Gamma_n$ at $t=\pm1$ are hereditary orders of
standard triangular form, and all other localisations are full matrix rings;
hence $\Gamma_n$ is hereditary \cite[\S39--40]{Reiner}. The case $n=1$ is clear.
A projective module is torsion-free over $\kappa[t]$, so it is zero if it is
finite-dimensional.
\end{proof}

Let $E=\sum_{v\in Q_0^p}e_v$, let $R=\prod_CA_C$, and let $B$ be the gentle
algebra obtained from $\Lambda^g$ by deleting the vertices in $Q_0^p$. For an
arrow $c$ of $Q^q$ ending at $v\in Q_0^p$, put $\sigma_c=1$ if $c=\alpha_v$ and
$\sigma_c=-1$ if $c=\beta_v$, and let $\kappa_c$ be the one-dimensional right
$R$-module at $v$ on which $\gamma_v$ acts by $\sigma_c$ and all $x_k,y_k$ act by
zero.

\begin{lemma}\label{lem:triangular}
There is an isomorphism
\[
\Lambda\cong\begin{pmatrix}B&M\\0&R\end{pmatrix},\qquad
M=\bigoplus_c\Lambda^gc\otimes_\kappa\kappa_c,
\]
where \(c\) runs over the arrows of \(Q^q\) ending in \(Q_0^p\).
For an arrow \(c\) of \(Q^q\) ending at \(v\in Q_0^p\), put
\[
\sigma_c=
\begin{cases}
1,& c=\alpha_v \text{ in a length-one cycle, or } c=\alpha_k
   \text{ with }v=k\text{ in a cycle of length }n\ge2,\\
-1,& c=\beta_v \text{ in a length-one cycle, or } c=\beta_k
   \text{ with }v=k\text{ in a cycle of length }n\ge2,
\end{cases}
\]
and let \(\kappa_c\) be the one-dimensional right \(R\)-module at \(v\) on which
\(\gamma_v\) acts by \(\sigma_c\) and all \(x_k,y_k\) act by zero. This module is
well defined because \(\sigma_c^2=1\).
\end{lemma}

\begin{proof}
By Hypothesis A, each $\Lambda^gc$ is a left $B$-module. Send the vertices and
arrows of $Q^q$ outside $Q_0^p$ to $B$, each arrow $c$ ending in $Q_0^p$ to
$c\otimes1\in M$, and the vertices in $Q_0^p$ and the arrows $\gamma_k,x_k,y_k$
to $R$. All defining relations are satisfied, so we obtain a surjective
homomorphism from $\Lambda$ onto the matrix algebra. Since $c\gamma_v=\sigma_cc$
and $cx_k=0=cy_{k-1}$, the algebra $\Lambda$ is spanned by a basis of $B$, the
non-zero paths of $\Lambda^g$ of positive length ending in $Q_0^p$, and the
elements of $R$. Their images are linearly independent, so the homomorphism is
injective.
\end{proof}

\begin{proof}[Proof of Theorem~\ref{thm:infinite}]
The algebra $B$ is finite-dimensional, $R$ is left and right Noetherian, and $M$
is finite-dimensional. Hence the triangular matrix ring of
Lemma~\ref{lem:triangular} is left and right Noetherian. The elements
$e_v,\gamma_v,\gamma_v^2,\dots$ correspond in $R$ to $1,t,t^2,\dots$ in a diagonal
entry of $\Gamma_n$, so they are linearly independent.
\end{proof}

\begin{proposition}\label{prop:connected}
Under the standing assumptions, $0$ and $1$ are the only central idempotents of
$\Lambda$. In particular, $\Lambda$ is not isomorphic to
$\Lambda^g\times\kappa[t]^{r}$ for any $r\ge1$.
\end{proposition}
\begin{proof}
Let $z$ be a central idempotent. Then $z=\sum_w e_wze_w$, and each summand is an
idempotent of $e_w\Lambda e_w$. This algebra is a finite-dimensional local
algebra if $w\notin Q_0^p$, and is $\kappa[\gamma_w]$ if $w\in Q_0^p$. Hence
$ze_w=\epsilon_we_w$ with $\epsilon_w\in\{0,1\}$. For every arrow
$a\colon u\to w$ we have $za=az$ and $a\ne0$, so $\epsilon_u=\epsilon_w$. Since
$Q$ is connected, $z\in\{0,1\}$. The last assertion follows because
$\Lambda^g\neq0$.
\end{proof}
\begin{definition}\label{def:isolated}
A pinched loop $\gamma_v$ of a cycle of length one is \emph{isolated} if no
arrow of $Q^q$ is incident to $v$.
\end{definition}
If $Q$ is connected, this happens only if $\Lambda\cong\kappa[\gamma_v]$. The
next two statements do not assume that $Q$ is connected.
\begin{lemma}\label{lem:isolatedsplit}
Suppose that all pinched cycles have length one and all pinched loops are
isolated. Let $B$ be obtained from $\Lambda^g$ by deleting the vertices in
$Q_0^p$. Then
\[
\Lambda\cong B\times\prod_{v\in Q_0^p}\kappa[\gamma_v],\qquad
\Lambda^g\cong B\times\prod_{v\in Q_0^p}\kappa e_v .
\]
\end{lemma}
\begin{proof}
No arrow of $Q^q$ is incident to a vertex of $Q_0^p$, so the bound quiver of
$\Lambda$ is the disjoint union of that of $B$ and the loops $\gamma_v$.
\end{proof}

\begin{corollary}\label{cor:gldimisolated}
Under the assumptions of Lemma~\ref{lem:isolatedsplit}, if
$Q_0^p\neq\varnothing$, then $\gldim\Lambda=\max\{1,\gldim\Lambda^g\}$.
\end{corollary}
\begin{proof}
The result follows from the fact that $\gldim\kappa[t]=1$ and $\gldim\Lambda^g=\gldim B$ (with
$\gldim 0=0$).
\end{proof}

\begin{lemma}\label{lem:isolatedconnected}
If $Q$ is connected and $\gamma_v$ is isolated, then $\Lambda\cong\kappa[\gamma_v]$
and $\gldim\Lambda=1$.
\end{lemma}
\begin{proof}
Note that, no arrow joins $v$ to another vertex and so $Q$ consists of $v$ and $\gamma_v$. Hence the result follows.
\end{proof}
\begin{remark}\label{rem:trichotomy}
Thus a connected pinched gentle algebra with cycles of length one either has no
pinched loop, or is isomorphic to $\kappa[t]$, or has pinched loops none of which
is isolated.
\end{remark}
\begin{remark}\label{rem:noncentral}
The pinched loops are in general not central: if $c\colon w\to v$ with
$v\in Q_0^p$, then $c\gamma_v=\pm c\neq0$, while $\gamma_vc=0$.
\end{remark}

\section{Simple modules and projective resolutions}\label{sec:resolutions}

Throughout this section the standing assumptions of
Section~\ref{subsec:pinched} are in force, and we use the notation of
Lemma~\ref{lem:triangular}. In particular $E\Lambda(1-E)=0$, so
$E\Lambda=E\Lambda E=R$. Right $R$-modules are regarded as $\Lambda$-modules on
which $1-E$ acts by zero. For $u\notin Q_0^p$, let $S_u=P_u/\rad P_u$, where
$\rad P_u$ is spanned by the paths of positive length starting at $u$. For \(x\in e_v\Lambda e_w\), we write
\[
x\cdot\colon e_w\Lambda\longrightarrow e_v\Lambda
\]
for the map given by left multiplication by \(x\).

\subsection{Simple modules}\label{subsec:simplepinched}

\begin{lemma}\label{lem:simples}
\begin{enumerate}[label=(\arabic*)]
\item Every right $R$-module $N$ satisfies $\pd_\Lambda N\le1$. If $N$ is
non-zero and finite-dimensional, then $\pd_\Lambda N=1$.
\item The simple right $\Lambda$-modules are the modules $S_u$, $u\notin Q_0^p$,
and the simple right $R$-modules. All of them are finite-dimensional.
\end{enumerate}
\end{lemma}

\begin{proof}
(1) Since $R=E\Lambda$ is a projective right $\Lambda$-module, a projective
resolution of $N$ over $R$ is also one over $\Lambda$. Hence
$\pd_\Lambda N\le\pd_RN\le1$ by Corollary~\ref{cor:hereditary}. If $N$ were
projective over $\Lambda$, then $N\cong N\otimes_\Lambda R$ would be projective
over $R$. By Corollary~\ref{cor:hereditary}, this is impossible if
$0\ne\dim_\kappa N<\infty$.

(2) Let $S$ be a simple $\Lambda$-module. Since \(E\Lambda=E\Lambda E\), for \(x\in S\) and \(\lambda\in\Lambda\) we have
\((xE)\lambda=x(E\lambda)\in SE\); hence \(SE\) is a submodule of \(S\).
If \(SE=S\), then \(S\) is a simple \(R\)-module. If
$SE=0$, then $S$ is a simple module over $\Lambda/\Lambda E\Lambda\cong B$, hence
isomorphic to some $S_u$. Finally, $R$ is finitely generated over a central
subalgebra which is a finite product of polynomial rings. By Nakayama's lemma a
simple $R$-module is annihilated by a maximal ideal of this subalgebra, so it is
finite-dimensional.
\end{proof}

\begin{proposition}\label{prop:simpleR}
Assume that $\kappa$ is algebraically closed, and let $C$ be a pinched cycle of
length $n$. The simple modules over $A_C$ are the following.
\begin{enumerate}[label=(\arabic*)]
\item If $n=1$: the one-dimensional modules $T^\lambda_v$, $\lambda\in\kappa$,
on which $\gamma_v$ acts by $\lambda$. There are exact sequences
\[
0\to P_v\xrightarrow{(\gamma_v-\lambda e_v)\cdot}P_v\to T_v^\lambda\to0 .
\]
\item If $n\ge2$ and $\lambda\ne\pm1$: one module $N_\lambda$ of dimension $n$
for each $\lambda$. For every vertex $k$ of $C$ there is an exact sequence
\[
0\to P_k\xrightarrow{(\gamma_k-\lambda e_k)\cdot}P_k\to N_\lambda\to0 .
\]
\item If $n\ge2$ and $\lambda=\pm1$: the one-dimensional modules
$T_k^\lambda$, $k\in\mathbb Z/n$, on which $\gamma_k$ acts by $\lambda$ and all
$x_i,y_i$ act by zero. There are exact sequences
\[
0\to\Omega_k^\lambda\to P_k\to T_k^\lambda\to0,
\]
where $\Omega_k^\lambda$ is projective, but is not isomorphic to \(e_w\Lambda\) for any \(w\in Q_0\).
\end{enumerate}
\end{proposition}

\begin{proof}
Case \textup{(1)} is clear. Let $n\ge2$ and identify $A_C$ with $\Gamma_n$ (Lemma~\ref{lem:cycle}). A simple module is annihilated by $t-\lambda$ for some $\lambda\in\kappa$. If $\lambda\ne\pm1$, the localisation of $\Gamma_n$ at
$t-\lambda$ is a full matrix ring, so there is exactly one such simple module, namely $e_k\Gamma_n/(t-\lambda)e_k\Gamma_n$. If $\lambda=\pm1$, the quotient of
the localisation by its radical is $\kappa^n$, which gives the modules $T_k^\lambda$.

It remains to consider $\Omega_k^\lambda=\ker(P_k\to T_k^\lambda)$. It is
projective by Corollary~\ref{cor:hereditary}. Regard the rows \(I_m=e_m\Gamma_n\) and \(\Omega_k^\lambda\) as lattices in
\(\kappa(t)^n\). Since
\[
\Gamma_n\otimes_{\kappa[t]}\kappa(t)=M_n(\kappa(t)),
\]
the centralizer of \(\Gamma_n\) in \(M_n(\kappa(t))\) consists of scalar
matrices. Hence any \(\Gamma_n\)-module isomorphism between these lattices
extends to scalar multiplication by an element of \(\kappa(t)^\times\). Hence, at each of $t=1$ and $t=-1$, the vectors of minimal
orders of vanishing of their entries differ by a constant vector. For $I_m$,
the order is $1$ exactly in the positions $j<m$ at $t=1$, and exactly in the
positions $j>m$ at $t=-1$. For $\Omega_k^1$, it is $1$ exactly in the positions
$j\le k$ at $t=1$, and $j>k$ at $t=-1$. Comparison at $t=1$ forces
$m\equiv k+1$, and comparison at $t=-1$ forces $m=k$ (indices $0,\dots,n-1$,
with $m$ read modulo $n$). This is impossible as $n\ge2$. For
$\Omega_k^{-1}$, the two comparisons force $m=k$ and $m\equiv k-1$, which is
again impossible. Modules $e_w\Lambda$ with $w$ outside $C$ are not isomorphic
to $\Omega_k^\lambda$ since $\Omega_k^\lambda e_w=0$ and $e_w\Lambda e_w\ne0$.
\end{proof}

\begin{proposition}\label{prop:simplepinched}
Let $v$ be the vertex of a pinched cycle of length one, and put
$S_v=e_v\Lambda/e_v\langle Q_1\rangle$. Then $P_v\cong\kappa[\gamma_v]$,
$e_v\langle Q_1\rangle=\gamma_v\Lambda\cong P_v$, and there is an exact sequence
\[
0\to P_v\xrightarrow{\gamma_v\cdot}P_v\to S_v\to0 .
\]
In particular, $S_v=T_v^0$ and $\pd_\Lambda S_v=1$.
\end{proposition}
\begin{proof}
By Hypothesis~A, $\gamma_v$ is the only arrow starting at $v$. Now use
Lemma~\ref{lem:infinite}; the module $S_v$ is not projective since $P_v$ is
indecomposable.
\end{proof}

\begin{lemma}\label{lem:simpleclassification}
Suppose that $\kappa$ is algebraically closed and all pinched cycles have length
one. The simple right $\Lambda$-modules are, without repetition, the modules
$S_v$, $v\in Q_0$, and $T_v^\lambda$, $v\in Q_0^p$, $\lambda\in\kappa^\ast$.
Moreover $\pd_\Lambda T_v^\lambda=\pd_\Lambda S_v=1$ for $v\in Q_0^p$.
\end{lemma}
\begin{proof}
Combine Lemma~\ref{lem:simples} with
Proposition~\ref{prop:simpleR}\textup{(1)}, noting that $S_v=T_v^0$ for
$v\in Q_0^p$.
\end{proof}

\begin{proposition}\label{prop:syzygy}
Let $k$ be a vertex of a pinched cycle of length $n$, and let
$\delta\in\{\alpha_k,\beta_k\}$, with $\epsilon=1$ if $\delta=\alpha_k$ and
$\epsilon=-1$ if $\delta=\beta_k$. Then $\delta\Lambda=\kappa\delta\cong
T_k^\epsilon$, and there is an exact sequence
\[
0\to\Omega_k^\epsilon\to P_k\xrightarrow{\delta\cdot}\delta\Lambda\to0
\]
with $\Omega_k^\epsilon$ projective. Hence $\pd_\Lambda\delta\Lambda=1$. If
$n=1$, then $\Omega_k^\epsilon=(\gamma_k-\epsilon e_k)\Lambda\cong P_k$. If
$n\ge2$, then \(\Omega_k^\epsilon\) is not isomorphic to \(e_w\Lambda\) for any
\(w\in Q_0\).
\end{proposition}
\begin{proof}
The relations give $\delta\gamma_k=\epsilon\delta$ and, for $n\ge2$,
$\delta x_k=0=\delta y_{k-1}$. So $\delta\Lambda=\kappa\delta$, and
$\delta\ne0$ by Lemma~\ref{lem:triangular}. Projectivity of the kernel and the
value of $\pd_\Lambda\delta\Lambda$ follow from Lemma~\ref{lem:simples} and
Corollary~\ref{cor:hereditary}. If $n=1$, then
$\delta f(\gamma_k)=f(\epsilon)\delta$, which gives the kernel. If $n\ge2$, the
last assertion is shown as in the proof of
Proposition~\ref{prop:simpleR}\textup{(3)}; that argument is valid over any
field.
\end{proof}

\begin{remark}
If $\kappa$ is not algebraically closed and $n=1$, the simple modules are
$\kappa[\gamma_v]/(f)$ with $f$ monic irreducible.
\end{remark}

\subsection{Projective dimensions of arrow ideals}\label{subsec:syzygypinched}

A \emph{path of relations} is a path $a_1a_2\cdots$ of arrows of $Q^q$ with
$a_ia_{i+1}\in\rho^q$ for all $i$. Since $\Lambda^g$ is gentle, for each arrow
$a$ there is a unique maximal path of relations starting with $a$. Let
$n_a\in\mathbb N\cup\{\infty\}$ be its length. Let $\tau_a=1$ if $n_a<\infty$ and
this path ends in $Q_0^p$, and $\tau_a=0$ otherwise.

\begin{lemma}\label{lem:arrowpd}
For every arrow \(a\) of \(Q^q\), \[ \pd_\Lambda a\Lambda= \begin{cases} n_a-1+\tau_a,& n_a<\infty,\\ \infty,& n_a=\infty. \end{cases} \]
\end{lemma}

\begin{proof}
Suppose first that $t(a)\in Q_0^p$. Then $a\Lambda=\kappa a$ is isomorphic to the
$R$-module $\kappa_a$, so $\pd_\Lambda a\Lambda=1$ by
Lemma~\ref{lem:simples}(1). By Hypothesis~A we have $n_a=1$ and $\tau_a=1$.

Now let $u=t(a)\notin Q_0^p$. By Lemma~\ref{lem:triangular} and Hypothesis~A,
$P_u$ has a basis consisting of the non-zero paths of $\Lambda^g$ starting at
$u$. Since $\Lambda^g$ is gentle, the kernel of the surjection
$P_u\to a\Lambda$, $z\mapsto az$, is $b\Lambda$ if there is an arrow $b$ with
$ab\in\rho^q$, and is zero otherwise. In the second case $a\Lambda\cong P_u$. In
the first case there is an exact sequence
\[
0\to b\Lambda\to P_u\to a\Lambda\to0 .
\]
It does not split: $\operatorname{End}_\Lambda(P_u)\cong e_u\Lambda e_u$ is
local, so $P_u$ is indecomposable, while $b\Lambda$ and $a\Lambda$ are non-zero.
Hence $a\Lambda$ is not projective and
$\pd_\Lambda a\Lambda=1+\pd_\Lambda b\Lambda$.

Let $a=a_1,a_2,\dots$ be the maximal path of relations. If $n_a<\infty$, then
$\pd_\Lambda a\Lambda=n_a-1+\pd_\Lambda a_{n_a}\Lambda$. By the cases above,
$\pd_\Lambda a_{n_a}\Lambda=\tau_a$. If $n_a=\infty$, then $t(a_i)\notin Q_0^p$
for all $i$, the $m$-th syzygy of $a\Lambda$ is $a_{m+1}\Lambda$, and no
$a_{m+1}\Lambda$ is projective. Hence $\pd_\Lambda a\Lambda=\infty$.
\end{proof}

\subsection{Simple modules at non-pinched vertices}\label{subsec:isolated}

For $u\notin Q_0^p$, let $d_u$ be the supremum of the lengths of the paths of
relations starting at $u$ (with $d_u=0$ if there is no arrow starting at $u$).

\begin{proposition}\label{prop:pdsimple}
For $u\notin Q_0^p$ we have
\[
\pd_\Lambda S_u=\max\bigl(\{0\}\cup\{n_a+\tau_a : s(a)=u\}\bigr).
\]
Consequently,
\[
\pd_\Lambda S_u=
\begin{cases}
d_u+1, & \text{if \(d_u<\infty\) and some path of relations of length \(d_u\)
starting at \(u\) ends in \(Q_0^p\),}\\[2mm]
d_u, & \text{otherwise, including the case \(d_u=\infty\).}
\end{cases}
\]
\end{proposition}

\begin{proof}
We have $\rad P_u=\bigoplus_{s(a)=u}a\Lambda$. If no arrow starts at $u$, then
$S_u=P_u$. Otherwise $S_u$ is not projective, since $P_u$ is indecomposable and
$\rad P_u\ne0$. Hence
$\pd_\Lambda S_u=1+\max_{s(a)=u}\pd_\Lambda a\Lambda$, and the claim follows from
Lemma~\ref{lem:arrowpd}.

If \(d_u=\infty\), then some arrow \(a\) with \(s(a)=u\) satisfies
\(n_a=\infty\). Since \(a\Lambda\) is a direct summand of \(\rad P_u\),
Lemma~\ref{lem:arrowpd} gives \(\pd_\Lambda a\Lambda=\infty\), and hence
\(\pd_\Lambda S_u=\infty\).
\end{proof}

\begin{corollary}\label{cor:resolutions}
Let $a=a_1,a_2,\dots$ be the maximal path of relations starting with the arrow
$a$, and put $P_i=P_{t(a_i)}$, $n=n_a$. The maps \(P_{i+1}\to P_i\) below are left multiplication by \(a_{i+1}\), and
the map \(P_1\to a\Lambda\) is left multiplication by \(a_1=a\). Then \(a\Lambda\)
has the following projective resolution.
\begin{enumerate}[label=(\arabic*)]
\item If $n=\infty$: $\cdots\to P_2\to P_1\to a\Lambda\to0$.
\item If $n<\infty$ and $\tau_a=0$:
$0\to P_n\to\cdots\to P_1\to a\Lambda\to0$.
\item If $\tau_a=1$:
$0\to\Omega_a\to P_n\to\cdots\to P_1\to a\Lambda\to0$, where
$\Omega_a=\ker(P_n\to a_n\Lambda)$ is a non-zero projective module.
\end{enumerate}
Consequently, for $u\notin Q_0^p$, a projective resolution of $S_u$ is obtained
by composing the direct sum of these resolutions over all arrows $a$ starting
at $u$ with the inclusion $\rad P_u\hookrightarrow P_u$.
\end{corollary}
\begin{proof}
Splice the short exact sequences in the proof of Lemma~\ref{lem:arrowpd}. In
case \textup{(3)}, $a_n\Lambda\cong\kappa_{a_n}$ is a non-zero finite-dimensional
$R$-module, so $\Omega_a$ is projective and non-zero by
Lemma~\ref{lem:simples}(1) and Corollary~\ref{cor:hereditary}.
\end{proof}

\section{Global dimension of a pinched gentle algebra}\label{sec:gldim}

In this section we prove Theorem~\ref{thm:gldim}. The standing assumptions of Section~\ref{subsec:pinched} remain in force, and $n_a,\tau_a$ are as in Section~\ref{sec:resolutions}.

\begin{proposition}\label{prop:reduction}
We have
\[
\gldim\Lambda=\max\bigl(\{1\}\cup\{\pd_\Lambda S_u : u\notin Q_0^p\}\bigr).
\]
\end{proposition}

\begin{proof}
By Lemma~\ref{lem:simples}(1), a non-zero finite-dimensional $R$-module has
projective dimension $1$ over $\Lambda$. Together with the modules $S_u$, this
gives the inequality $\ge$.

For the converse, let \(N\) be a finitely generated right \(\Lambda\)-module.
Since \(E\Lambda=E\Lambda E\), for \(x\in N\) and \(\lambda\in\Lambda\) we have
\((xE)\lambda=x(E\lambda)\in NE\); hence \(NE\) is a submodule of \(N\). It is
annihilated by \((1-E)\Lambda\), so it is a right \(R\)-module, and
\(\pd_\Lambda NE\le1\). The quotient \(N/NE\) is a finitely generated module over
\(\Lambda/\Lambda E\Lambda\cong B\). As \(B\) is finite-dimensional, \(N/NE\) has a
finite filtration with factors of the form \(S_u\), \(u\notin Q_0^p\). The claim now
follows from the exact sequence \(0\to NE\to N\to N/NE\to0\).
\end{proof}

\begin{proof}[Proof of Theorem~\ref{thm:gldim}]
Let $m=\max(\{0\}\cup\{n_a+\tau_a : a\in Q^q_1\})$. By Hypothesis~A every arrow
of $Q^q$ starts outside $Q_0^p$. Hence
Propositions~\ref{prop:pdsimple} and~\ref{prop:reduction} give
$\gldim\Lambda=\max\{1,m\}$.

Since $\Lambda^g$ is gentle, $d=\gldim\Lambda^g$ is the supremum of the lengths
of the paths of relations, that is, $d=\sup(\{0\}\cup\{n_a : a\in Q^q_1\})$.
Since $\tau_a\in\{0,1\}$ and $Q_1^q$ is finite, $m<\infty$ if and only if
$d<\infty$.

Suppose that $d<\infty$. Then $d\le m\le d+1$, and $m=d+1$ if and only if
$n_a=d$ and $\tau_a=1$ for some arrow $a$. For $d\ge1$, this means precisely that
some path of relations of length $d$ ends in $Q_0^p$, because such a path cannot
be extended. If $d=0$, then $Q^q$ has no arrows, so $m=0$ and
$\gldim\Lambda=1$.
\end{proof}

\begin{lemma}\label{lem:projectivecomparison}
The subalgebra of $\Lambda$ generated by the vertices and arrows of $Q^q$ is
$\Lambda^g$. For $u\notin Q_0^p$ we have $e_u\Lambda=e_u\Lambda^g$. Every
projective right $\Lambda$-module is projective over $\Lambda^g$; hence
$\pd_{\Lambda^g}M\le\pd_\Lambda M$ for every right $\Lambda$-module $M$. More precisely,
\[
e_p\Lambda\cong\bigoplus_{k\in Q_0^p} S_k^{(B_{pk})}
\]
as right \(\Lambda^g\)-modules, where \(B_{pk}\) is a basis of \(e_p\Lambda e_k\)
and \(S_k=e_k\Lambda^g\). Since no arrow of \(Q^q\) starts at \(k\), \(S_k\) is
simple projective over \(\Lambda^g\).
\end{lemma}
\begin{proof}
The first two assertions follow from Lemma~\ref{lem:triangular}. For
$p\in Q_0^p$, we have $e_p\Lambda(1-E)=0$, and every arrow of $Q^q$ starts
outside $Q_0^p$. So the arrows of $Q^q$ act by zero on $e_p\Lambda$, which is
therefore a direct sum of simple projective $\Lambda^g$-modules.
\end{proof}
\begin{definition}\label{def:reachable}
A vertex $v\in Q_0^p$ is \emph{reachable} from $w$ if $P_v^g$ is a direct summand
of some syzygy in the minimal projective resolution of $S_w$ over $\Lambda^g$.
\end{definition}
\begin{lemma}\label{lem:reachablefirstsyzygy}
If $c\colon w\to v$ is an arrow of $Q^q$ with $v\in Q_0^p$, then $P_v^g$ is a
direct summand of $\Omega^1_{\Lambda^g}(S_w)$. In particular, $v$ is reachable
from $w$.
\end{lemma}
\begin{proof}
Since, no arrow of \(Q^q\) starts at \(v\), we get \(c\Lambda^g=\kappa c\cong P_v^g=S_v\),
and \(c\Lambda^g\) is a direct summand of \(\rad P_w^g=\Omega^1_{\Lambda^g}(S_w)\). Hence the result follows.
\end{proof}
\begin{proposition}\label{prop:localbound}
Let $u\notin Q_0^p$ and $d_u=\pd_{\Lambda^g}S_u<\infty$, and let $P^g_{d_u}$ be
the last term of the minimal projective resolution of $S_u$ over $\Lambda^g$.
Then $\pd_\Lambda S_u=d_u+1$ if $P^g_{d_u}$ has a summand $P_v^g$ with
$v\in Q_0^p$, and $\pd_\Lambda S_u=d_u$ otherwise.
\end{proposition}
\begin{proof}
The summands of $P^g_{d_u}$ are the projectives at the end points of the paths
of relations of length $d_u$ starting at $u$ (at $u$ itself if $d_u=0$). Now the result follows by Proposition~\ref{prop:pdsimple}.
\end{proof}
\begin{corollary}\label{cor:exact}
Let $d=\gldim\Lambda^g<\infty$. Suppose that for some $w\in Q_0$ with
$\pd_{\Lambda^g}S_w=d$, the term $P^g_d$ of the minimal resolution of $S_w$ has
a summand $P_v^g$ with $v\in Q_0^p$. Then $\gldim\Lambda=d+1$.
\end{corollary}
\begin{proof}
If $d\ge1$, then some path of relations of length $d$ ends in $Q_0^p$; apply
Theorem~\ref{thm:gldim}. If $d=0$, then $\gldim\Lambda=1$ by
Theorem~\ref{thm:gldim}.
\end{proof}
\begin{remark}\label{rem:mechanism}
The extra step arises as follows. The last syzygy $c\Lambda^g$ is projective
over $\Lambda^g$, but the $\Lambda$-module $c\Lambda\cong\kappa_c$ has projective
dimension $1$. Since a path of relations stops at a pinched vertex, this happens
at most once along each path, and contributions of different pinched vertices do
not accumulate.
\end{remark}
\begin{example}\label{ex:pinchedcylinderlocal}
For the pinched cylinder, $0\to P^g_1\to P^g_2\to S_2\to0$ is the minimal
resolution over $\Lambda^g$, and $\pd_\Lambda S_2=2$.
\end{example}
\begin{remark}\label{rem:allmodules}
By Auslander's theorem \cite{Aus55}, the global dimension may be computed on
cyclic modules. Hence Theorem~\ref{thm:gldim} also holds for arbitrary modules.
\end{remark}

\begin{corollary}\label{cor:bounds}
If $d<\infty$, then $\max\{1,d\}\le\gldim\Lambda\le d+1$. In particular, if
$\Lambda^g$ has no arrows, then $\gldim\Lambda=1$.
\end{corollary}

\begin{proof}
This follows immediately from Theorem~\ref{thm:gldim}.
\end{proof}

\begin{corollary}\label{cor:algorithm}
Under the standing assumptions, $\operatorname{gl.dim}\Lambda$ and
$\operatorname{fin.dim}\Lambda$ can be computed from $(Q,I)$ in time
$O(|Q_0|+|Q_1|)$.
\end{corollary}

\begin{proof}
Form the directed graph whose vertices are the arrows of $Q^g$, with an edge
$a\to b$ whenever $ab$ is a relation of $\Lambda^g$. By gentleness every
vertex of this graph has in-degree and out-degree at most one, so it is a
disjoint union of paths and cycles. One traversal finds the cycles and, for
each arrow $a$ on a path, the number $n_a$ and whether the path ends at a
pinched vertex. Now apply Theorems~\ref{thm:gldim} and~\ref{thm:findim}.
\end{proof}

\begin{example}\label{ex:pinchedcylinderglobal}
For the pinched cylinder of Example~\ref{ex:pinchedcylinder}, $\Lambda^g$ is the
path algebra of $2\to1\leftarrow3$, so $d=1$. The arrow $2\to1$ is a path of
relations of length $1$ ending at the pinched vertex. Hence
$\gldim\Lambda=2$.
\end{example}

\begin{example}\label{ex:nojump}
Let $\Lambda^g$ be given by arrows $a\colon1\to2$, $b\colon2\to3$,
$c\colon1\to v$ with $ab=0$, and attach a pinched loop $\gamma$ at $v$ with
$c\gamma=c$. Then $d=2$. The only path of relations of length $2$ is $ab$, which
does not end at $v$. Hence $\gldim\Lambda=2$.
\end{example}

\begin{example}\label{ex:longcycle}
Assume $\operatorname{char}\kappa\ne2$. Let $u\xrightarrow{c}w\xrightarrow{a}0$
with $ca=0$, and attach a pinched cycle of length two with vertices $0,1$, where
$a\gamma_0=a$. Then $d=2$, and the path of relations $ca$ ends at a pinched
vertex. Hence $\gldim\Lambda=3$.
\end{example}

\section{Finitistic dimension of a pinched gentle algebra}\label{sec:findim}

In this section we prove Theorem~\ref{thm:findim}. The standing assumptions of
Section~\ref{subsec:pinched} remain in force. Recall that $\findim\Lambda$ is
taken over finitely generated right modules, and that $A_0$ is the set of arrows
$a$ of $Q^q$ for which there is no arrow $b$ with $ba\in\rho^q$.

For an arrow $c$ of $Q^q$, consider the sequence $c=c_1,c_2,\dots$ of arrows with
$c_{i+1}c_i\in\rho^q$. Let $m_c\in\mathbb N\cup\{\infty\}$ be its length, and put
$h=\max(\{0\}\cup\{n_a+\tau_a : a\in A_0\})$.

\begin{lemma}\label{lem:leftideals}
Let \(X\) be a right \(\Lambda\)-module with \(\pd_\Lambda X<\infty\), and let
\(c\) be an arrow of \(Q^q\).
\begin{enumerate}[label=(\arabic*)]
\item If $m_c=\infty$, then $\Tor^\Lambda_j(X,\Lambda c)=0$ for all $j\ge1$.
\item If $m_c<\infty$, then $\Tor^\Lambda_j(X,\Lambda c)=0$ for all $j\ge m_c$,
and $m_c\le h$.
\item If $t(c)\in Q_0^p$, then $m_c<\infty$ and $m_c\le h-1$.
\end{enumerate}
\end{lemma}

\begin{proof}
By Hypothesis~A, $s(c)\notin Q_0^p$. Since $\Lambda^g$ is gentle, there is an
exact sequence of left modules
\[
0\to\Lambda c'\to\Lambda e_{s(c)}\xrightarrow{\ \cdot c\ }\Lambda c\to0,
\]
where $c'$ is the arrow with $c'c\in\rho^q$, and $\Lambda c'$ is read as $0$ if
there is no such arrow. Hence
$\Tor_j(X,\Lambda c_i)\cong\Tor_{j-1}(X,\Lambda c_{i+1})$ for $j\ge2$.

(1) Consider the directed graph whose vertices are the arrows of \(Q^q\), with an
edge \(c_i\to c_{i+1}\) whenever \(c_{i+1}c_i\in\rho^q\). By gentleness every
vertex has in-degree and out-degree at most one, so every connected component is
a directed path or a directed cycle. An infinite sequence \((c_i)\) must
therefore be purely periodic, say of period \(p\). Thus
\(\Tor_j(X,\Lambda c)\cong\Tor_{j+p}(X,\Lambda c)\) for all \(j\ge1\), and these
groups vanish because \(\pd_\Lambda X<\infty\).

(2) The module $\Lambda c_{m_c}$ is projective, so $\pd_\Lambda\Lambda c\le m_c-1$.
Moreover $a=c_{m_c}$ lies in $A_0$, and $a=c_{m_c},\dots,c_1=c$ is a path of
relations. Hence $m_c\le n_a\le h$.

(3) If the sequence were periodic, then some arrow of $Q^q$ would start at
$t(c)$, contradicting Hypothesis~A. So $m_c<\infty$. By Hypothesis~A the path in
(2) cannot be extended beyond $c$, so $n_a=m_c$ and $\tau_a=1$.
\end{proof}

\begin{proof}[Proof of Theorem~\ref{thm:findim}]
Let $H=\max\{1,h\}$ and let $\operatorname{Findim}\Lambda$ be the supremum of
$\pd_\Lambda X$ over \emph{all} right modules $X$ with $\pd_\Lambda X<\infty$.
We show that $\findim\Lambda=\operatorname{Findim}\Lambda=H$.

\emph{Lower bound:} A simple $R$-module has projective dimension $1$. For
$a\in A_0$ and $u=s(a)$, the module $a\Lambda$ is a non-zero proper submodule of
the indecomposable projective $P_u$, so
$\pd_\Lambda P_u/a\Lambda=1+\pd_\Lambda a\Lambda=n_a+\tau_a$. Hence
$\findim\Lambda\ge H$.

\emph{Upper bound:} Let $\pd_\Lambda X<\infty$ and $i>H$. We show that
$\operatorname{Ext}^i_\Lambda(X,N)=0$ for every right module $N$. Since
$E\Lambda=E\Lambda E$, there is an exact sequence $0\to NE\to N\to N/NE\to0$,
where $NE$ is an $R$-module and $N/NE$ is a $B$-module.

(a) As $B$ is finite-dimensional, $N/NE$ has a finite filtration whose factors
are direct sums of modules $\Hom_\kappa(L_u,V)$, where $u\notin Q_0^p$, $V$ is a
vector space and $L_u=\Lambda e_u/\rad\Lambda e_u$. Now
\[
\operatorname{Ext}^i_\Lambda(X,\Hom_\kappa(L_u,V))\cong
\Hom_\kappa(\Tor_i^\Lambda(X,L_u),V),
\]
and, since \(i>H\ge1\) so \(i\ge2\),
\[
\Tor_i^\Lambda(X,L_u)\cong\Tor_{i-1}^\Lambda(X,\rad\Lambda e_u),
\]
where \(\rad\Lambda e_u=\bigoplus_{t(c)=u}\Lambda c\). This vanishes by
Lemma~\ref{lem:leftideals}.

(b) We have $R\cong\Lambda/(1-E)\Lambda$, and there is an exact sequence of left
$\Lambda$-modules
\[
0\to(1-E)\Lambda E\to\Lambda E\to R\to0,\qquad
(1-E)\Lambda E=\bigoplus_c\Lambda c,
\]
where $c$ runs over the arrows of $Q^q$ ending in $Q_0^p$. If \(H\ge2\), Lemma~\ref{lem:leftideals}\textup{(3)}, applied to the long exact
sequence of \(\Tor\) associated with this short exact sequence, gives
\(\Tor_q^\Lambda(X,R)=0\) for all \(q\ge H\). Suppose that \(H=1\). Then no
arrow of \(Q^q\) ends in \(Q_0^p\): by Hypothesis~A such an arrow \(c\) is the
last arrow of a path of relations starting at some \(a\in A_0\), whence
\(n_a+\tau_a\ge2\). Thus \((1-E)\Lambda E=0\), so \(R\cong\Lambda E\) is a
projective left \(\Lambda\)-module and \(\Tor_q^\Lambda(X,R)=0\) for all
\(q\ge1\).

(c) Let $P_\bullet$ be a projective resolution of $X$ and
$C=P_\bullet\otimes_\Lambda R$. This is a complex of projective $R$-modules with
$H_q(C)=\Tor^\Lambda_q(X,R)$, and
$\Hom_\Lambda(P_\bullet,NE)\cong\Hom_R(C,NE)$. Since $R$ is hereditary, the
universal coefficient theorem gives
\[
0\to\operatorname{Ext}^1_R(H_{i-1}(C),NE)\to
\operatorname{Ext}^i_\Lambda(X,NE)\to\Hom_R(H_i(C),NE)\to0 .
\]
Both outer terms vanish because $i-1\ge H$.

By \textup{(a)} and \textup{(c)}, $\operatorname{Ext}^i_\Lambda(X,N)=0$. Hence
$\pd_\Lambda X\le H$.
\end{proof}

\begin{proof}
By Theorem~\ref{thm:gldim}, $\gldim\Lambda<\infty$, so every finitely generated
module has finite projective dimension.
\end{proof}

\begin{example}\label{ex:findimcylinder}
For the pinched cylinder, $A_0$ consists of the two arrows of $Q^q$, and
$n_a=\tau_a=1$ for both. Hence $\findim\Lambda=2=\gldim\Lambda$.
\end{example}

\begin{example}\label{ex:findiminfinite}
Let $Q^q$ consist of a loop $x$ at $u$ and an arrow $c\colon u\to v$, with
$x^2=0$, and attach a pinched loop $\gamma$ at $v$ with $c\gamma=c$. Then
$\gldim\Lambda=\infty$. Here $A_0=\{c\}$, $n_c=1$ and $\tau_c=1$, so
$\findim\Lambda=2$.
\end{example}

\section{Marked surfaces with conical singularities}\label{sec:geometric}

In this section we recall Bodin's surface model for pinched gentle algebras whose
pinched cycles have length one, prove Theorem~\ref{thm:splitting}, and deduce a
description of the global and finitistic dimensions in terms of the split
surface. We consider ungraded modules; gradings play no role in the homological
statements.

\subsection{Conical singularities and admissible dissections}\label{subsec:conical}

\begin{definition}[Surface with conical singularities]\label{def:conicalsurface}
A \emph{topological oriented surface with conical singularities} is a compact topological space $S$ together with a finite set $C \subseteq S$ of points, called \emph{conical singularities}, such that every point of $S$ admits a neighbourhood homeomorphic to one of the following:
\begin{enumerate}[label=(\roman*)]
\item the open unit disk $D$ of $\mathbb{R}^2$;
\item the half disk $D \cap H$, where $H$ is the closed upper half plane of $\mathbb{R}^2$;
\item the wedge sum $C_0 = D \sqcup D' /\! \sim$ of two pointed open disks, where the two marked points are explicitly identified.
\end{enumerate}
The points of $C$ strictly correspond to the singular point of the wedge sum $C_0$ detailed in case (iii). The complement $S \setminus C$ is structurally assumed to be an oriented surface with boundary.
\end{definition}

\begin{definition}[Marked surface with conical singularities]\label{def:markedconical}
A \emph{marked surface with conical singularities} is a tuple $(S, C, M \sqcup P)$ where
\begin{enumerate}[label=(\roman*)]
\item $S$ is an oriented surface featuring conical singularities $(S, C)$;
\item $P = P_\circ \sqcup P_\bullet$ is a finite set of points located in the interior of $S \setminus C$, formally called \emph{punctures}, respectively represented by the symbols $\circ$ and $\bullet$;
\item $M = M_\circ \sqcup M_\bullet$ is a finite set of points residing on the boundary of $S \setminus C$, called \emph{marked points}, respectively represented by the symbols $\circ$ and $\bullet$.
\end{enumerate}
The marked points in $M$ are required to strictly alternate between the two colors along each boundary component, and each boundary component must independently contain at least one marked point.
\end{definition}

\begin{remark}\label{rem:comparisonmarked}
Definition \ref{def:markedconical} naturally extends the traditional notion of a marked surface by permitting the surface $S$ to harbor conical singularities. When $C = \emptyset$, we smoothly recover the classical geometric definition. The direct comparison with the conventions of Opper, Plamondon, and Schroll is as follows: the $\circ$-points $M_\circ$ map to the marked points of the usual definition, the $\bullet$-points $M_\bullet$ map to the unmarked boundary segments, the $\circ$-punctures $P_\circ$ map to the traditional punctures, and the $\bullet$-punctures $P_\bullet$ represent the unmarked boundary components.
\end{remark}

\begin{definition}[$\circ$-arc]\label{def:circarc}
A \emph{$\circ$-arc} on $(S, C, M \sqcup P)$ is a non-contractible curve on $S$ with fixed endpoints residing in $M_\circ \sqcup P_\circ$. Every curve is evaluated strictly up to homotopy fixing the endpoints. A $\circ$-arc is topologically permitted to pass through points of $C$.
\end{definition}

\begin{definition}[Simple admissible dissection]\label{def:simpledissection}
Let $(S, C, M \sqcup P)$ be a marked surface equipped with conical singularities. A \emph{simple admissible dissection} on $S$ is defined as a collection $\Delta$ of $\circ$-arcs that mathematically do not intersect in the interior of $S$, and that strictly satisfy the following conditions:
\begin{enumerate}[label=(\arabic*)]
\item For each conical singularity $c \in C$, there exists exactly one arc $\gamma_c$ within $\Delta$ that passes through $c$. The arc $\gamma_c$ intrinsically traverses $c$ exactly once and rigorously avoids all other singularities.
\item The collection $\Delta_\parallel$ of arcs on the splitting $S_\parallel$ (Definition \ref{def:splitting}) that is induced from $\Delta$ by geometrically severing each arc $\gamma_c$ into two halves constitutes a valid admissible dissection of $S_\parallel$.
\end{enumerate}
\end{definition}

\begin{definition}[Splitting]\label{def:splitting}
Let $(S, C, M \sqcup P)$ be a marked surface with conical singularities. The \emph{splitting} of $S$ is the marked surface $S_\parallel$ obtained topographically from $S$ by replacing each conical singularity $c \in C$ with two distinct $\circ$-punctures $p_\alpha^c$ and $p_\beta^c$. The boundary of $S_\parallel$ remains functionally identical to the boundary of $S \setminus C$, and the marked points alongside the non-singular punctures remain totally unchanged.
\end{definition}

\begin{remark}\label{rem:splitting}
The splitting construction possesses the following formal geometric interpretation. The quotient map $S_\parallel \to S$ surgically identifies the two $\circ$-punctures $p_\alpha^c$ and $p_\beta^c$ to reconstruct the conical singularity $c$. Conversely, given a marked surface $S_\parallel$ paired with a fixed-point-free involution $\iota$ acting on a subset $P_\circ^\iota$ of the $\circ$-punctures, the quotient space $S_\parallel/\iota$ operates identically as a marked surface with conical singularities. The two topological constructions act perfectly inverse to each other, as verified in \cite[Remark 2.4.9]{Bod26}.
\end{remark}

\begin{definition}[Graded simple admissible dissection]\label{def:gradeddissection}
Let $\Delta$ be a simple admissible dissection of $(S,C,M\sqcup P)$. A
\emph{grading} of $\Delta$ assigns an integer to each minimal oriented angle
between arcs of $\Delta$ at a point of $M_\circ\sqcup P_\circ$.
\end{definition}

\begin{remark}\label{rem:grading}
No degrees are attached at the conical singularities. On the splitting
$S_\parallel$, the angles at the punctures $p^c_\alpha,p^c_\beta$ are given
degree zero \cite[Remark 2.4.9]{Bod26}.
\end{remark}

\subsection{The correspondence with pinched gentle algebras}\label{subsec:correspondence}

\begin{theorem}[{\cite[Proposition 2.4.10]{Bod26}}]\label{thm:bodincorrespondence}
There is a bijection between equivalence classes of graded pinched gentle quivers
with pinched cycles of length one and homeomorphism classes of marked surfaces
with conical singularities endowed with a graded simple admissible dissection,
excluding the degenerate case described in \cite[Remark 2.4.9]{Bod26}.
\end{theorem}

From now on, all pinched cycles have length one and both $\alpha_v$ and $\beta_v$
exist for every $v\in Q_0^p$. Let $\Lambda'$ be the algebra obtained by replacing
each $v\in Q_0^p$ by two vertices $v_\alpha,v_\beta$, where $\alpha_v$ ends at
$v_\alpha$ and $\beta_v$ ends at $v_\beta$, with loops $\gamma_\alpha$ at
$v_\alpha$ and $\gamma_\beta$ at $v_\beta$ satisfying
$\alpha_v\gamma_\alpha=0=\beta_v\gamma_\beta$. Then $\Lambda'$ is locally gentle,
and it is the algebra of the split dissection $(S_\parallel,\Delta_\parallel)$
\cite{Bod26}. The arc $v$ through the singularity is cut into the two arcs
$v_\alpha$ and $v_\beta$, and the loops $\gamma_\alpha,\gamma_\beta$ are the
angles at the two new $\circ$-punctures.

\subsection{Splitting and homological dimensions}\label{subsec:geometricgldim}

\begin{proof}[Proof of Theorem~\ref{thm:splitting}]
As in Lemma~\ref{lem:triangular}, Hypothesis~A gives
\[
\Lambda'\cong\begin{pmatrix}B&M'\\0&R'\end{pmatrix},\qquad
R'=\prod_{v\in Q_0^p}\bigl(\kappa[\gamma_\alpha]\times\kappa[\gamma_\beta]\bigr),\qquad M'=\bigoplus_c\Lambda^gc\otimes_\kappa\kappa'_c,
\]
where $c$ runs over the arrows of $Q^q$ ending in $Q_0^p$, and $\kappa'_c$ is the
one-dimensional $R'$-module at $t(c)$ on which the loop acts by zero. The ring
$R'$ is hereditary Noetherian and has no non-zero finite-dimensional projective
modules.

Let $a$ be an arrow of $Q^q$. If $t(a)$ is one of the new vertices, then
$a\Lambda'=\kappa a$ is a finite-dimensional $R'$-module, so it has projective
dimension $1$. Otherwise the exact sequences in the proof of
Lemma~\ref{lem:arrowpd} hold over $\Lambda'$. Hence
$\pd_{\Lambda'}a\Lambda'=n_a-1+\tau_a$. The arguments of
Propositions~\ref{prop:pdsimple} and~\ref{prop:reduction} now apply to
$\Lambda'$ and give the same values as for $\Lambda$.
\end{proof}

A polygon of $\Delta_\parallel$ is the closure of a connected component of the
complement of the arcs. Its arc sides are counted with multiplicity.

\begin{corollary}\label{cor:surfacedim}
\begin{enumerate}[label=(\arabic*)]
\item If some polygon of $\Delta_\parallel$ contains a $\bullet$-puncture, then
$\gldim\Lambda=\infty$. Otherwise $\gldim\Lambda=N-1$, where $N$ is the largest
number of arc sides of a polygon.
\item Let $N_\partial$ be the largest number of arc sides of a polygon whose
$\bullet$-point lies on the boundary, with $N_\partial=0$ if there is no such
polygon. Then $\findim\Lambda=\max\{1,N_\partial-1\}$.
\end{enumerate}
\end{corollary}

\begin{proof}
A path of relations in $\Lambda'$ consists of consecutive angles of one polygon.
A polygon with a $\bullet$-puncture and $m$ arc sides gives a cyclic path of
relations. A polygon with a boundary $\bullet$-point and $m\ge2$ arc sides gives
a maximal path of relations of length $m-1$.

The paths of relations of \(\Lambda'\) are those of \(\Lambda^g\), possibly
followed by \(\gamma_\alpha\) or \(\gamma_\beta\), together with the loops
\(\gamma_\alpha,\gamma_\beta\) themselves. Hence the largest length of such a
path is \(\max(\{1\}\cup\{n_a+\tau_a:a\in Q_1^q\})\), where we set
\(n_a+\tau_a=\infty\) if \(n_a=\infty\). This equals \(\gldim\Lambda\) by
Theorem~\ref{thm:gldim} and its proof, and gives \textup{(1)}. Since both
\(\alpha_v\) and \(\beta_v\) exist, the loops \(\gamma_\alpha,\gamma_\beta\)
have predecessors and are not first arrows of maximal finite paths of relations;
the arrows of \(Q^q\) that are first arrows of maximal finite paths of relations
are precisely those in \(A_0\), and the corresponding lengths are \(n_a+\tau_a\).
Now \textup{(2)} follows from Theorem~\ref{thm:findim}.
\end{proof}

\begin{definition}\label{def:isolatedsingularity}
Let $S$ be connected. A conical singularity $c$ is \emph{isolated} if
$\Delta=\{\gamma_c\}$.
\end{definition}
\begin{example}\label{ex:geomisolated}
Let $S$ be obtained from two disks, each with one $\circ$-point and one
$\bullet$-point on its boundary, by identifying an interior point of one with an
interior point of the other. Let $\gamma_c$ join the two $\circ$-points through
the singularity $c$. Then $\Delta=\{\gamma_c\}$ is a simple admissible
dissection and $c$ is isolated. The corresponding algebra is $\kappa[\gamma]$,
with $\Lambda^g=\kappa$.
\end{example}
\begin{theorem}\label{thm:geomisolated}
In the situation of Example~\ref{ex:geomisolated}, $\gldim\Lambda=1$, while
$\gldim\Lambda^g=0$.
\end{theorem}
\begin{proof}
This is Lemma~\ref{lem:isolatedconnected}.
\end{proof}

\begin{theorem}\label{thm:geomnonisolated}
Let $\gldim\Lambda^g=d<\infty$, and suppose that for some vertex $w$ with
$\pd_{\Lambda^g}S_w=d$ the last term of the minimal projective resolution of
$S_w$ over $\Lambda^g$ has a summand $P_v^g$ with $v\in Q_0^p$. Then
$\gldim\Lambda=d+1$.
\end{theorem}
\begin{proof}
This is Corollary~\ref{cor:exact}.
\end{proof}
\begin{remark}\label{rem:geometriccontent}
Two comparisons should be distinguished. Under the hypotheses of
Theorem~\ref{thm:splitting}, contracting curves does not change the global
dimension relative to the split surface $S_\parallel$, whose algebra is
$\Lambda'$. Relative to $\Lambda^g$, which is not the algebra of $S_\parallel$,
the global dimension is either unchanged or increases by one
(Theorem~\ref{thm:gldim}).
\end{remark}
\begin{remark}\label{rem:multiplesingularities}
Under Hypothesis~A, several conical singularities do not produce cumulative
increases: $\gldim\Lambda\le\gldim\Lambda^g+1$ whenever
$\gldim\Lambda^g\ge1$.
\end{remark}

\begin{example}[Pinched cylinder]\label{ex:pinchedcylindersurface}
Here $\Lambda'$ is the product of two copies of the algebra given by an arrow
$a\colon u\to w$ and a loop $\gamma$ at $w$ with $a\gamma=0$. Accordingly,
$S_\parallel$ is the disjoint union of two disks, each with one $\circ$-puncture,
two arcs, and two marked points of each colour on the boundary. The two polygons
of each disk have $1$ and $3$ arc sides. Hence
$\gldim\Lambda=\findim\Lambda=2$. The surface $S$ is obtained by identifying the
two $\circ$-punctures.
\end{example}

\begin{remark}
For pinched cycles of length at least two, Theorems~\ref{thm:gldim}
and~\ref{thm:findim} apply, but we do not give a surface description of these
dimensions here.
\end{remark}

\begin{corollary}\label{thm:findimfinite}
If $\gldim\Lambda<\infty$, then
$\findim\Lambda=\operatorname{Findim}\Lambda=\gldim\Lambda$. In particular,
under the hypotheses of Corollary~\ref{cor:exact}, all three equal $d+1$.
\end{corollary}
\begin{corollary}\label{thm:findimisolated}
Suppose that all pinched cycles have length one, all pinched loops are isolated
and $Q_0^p\neq\varnothing$. Then $\findim\Lambda=\max\{1,\findim\Lambda^g\}$.
\end{corollary}
\begin{proof}
Apply Lemma~\ref{lem:isolatedsplit} and $\findim\kappa[t]=1$.
\end{proof}
\begin{example}\label{ex:findimisolated}
For $\Lambda=\kappa[\gamma_v]$ we have $\Lambda^g=\kappa$ and
$\findim\Lambda=\gldim\Lambda=1$.
\end{example}

\section{Relation with other classes of algebras}\label{sec:beyond}

In this section we compare pinched gentle algebras with skew-gentle algebras,
another class obtained by modifying gentle algebras.

\subsection{Skew-gentle algebras}\label{subsec:skewgentle}

Skew-gentle algebras were introduced by Gei{\ss} and de la Pe\~na \cite{GdlP99}.

\begin{definition}[Skew-gentle algebra]\label{def:skewgentle}
Let $Q$ be a finite quiver, $\mathrm{Sp}$ a set of loops of $Q$, called
\emph{special loops}, and $I$ a set of paths of length two, such that
$\kappa Q/\langle I\cup\{f^2: f\in\mathrm{Sp}\}\rangle$ is a gentle algebra.
The algebra
\[
\kappa Q/\langle I\cup\{f^2-f: f\in\mathrm{Sp}\}\rangle
\]
is called \emph{skew-gentle}.
\end{definition}

\begin{example}\label{ex:skewnotbiserial}
Take $u\xrightarrow{\alpha}v\xrightarrow{\beta}w$ with $\alpha\beta=0$ and
special loops at $v$ and $w$. The resulting skew-gentle algebra is
finite-dimensional. Its basic presentation has arrows $a_s\colon u\to v_s$ and
$b_{st}\colon v_s\to w_t$, $s,t\in\{+,-\}$, with relations
$a_+b_{+t}+a_-b_{-t}=0$ for $t=\pm$. Both $a_+b_{++}$ and $a_+b_{+-}$ are
non-zero, so this presentation is not special biserial. Moreover, the algebra is not biserial. Suppose that \(\rad P_u=U+V\) with
\(U,V\) uniserial. Since the top of \(\rad P_u\) is \(S_{v_+}\oplus S_{v_-}\),
we may assume that the top of \(U\) is \(S_{v_+}\). Then \(U\) is generated by an
element of \(Ue_{v_+}\subseteq P_ue_{v_+}=\kappa a_+\), so \(U=a_+\Lambda\).
But \(\rad(a_+\Lambda)\cong S_{w_+}\oplus S_{w_-}\), so \(a_+\Lambda\) is not uniserial, a contradiction.
\end{example}
\begin{remark}\label{rem:skewgentlegldim}
Skew-gentle algebras were introduced in \cite{GdlP99} and form a class of
clannish algebras \cite{CB89}; for their surface models with orbifold points see
\cite{AB22}. If $\operatorname{char}\kappa\neq2$ and $\Gamma$ is Morita
equivalent to a skew group algebra $A*\mathbb Z_2$ with $A$ gentle, then
$\gldim\Gamma=\gldim A$ \cite{RR85}.
\end{remark}

\begin{remark}\label{rem:skewgentlefinite}
Let $\kappa$ be algebraically closed and $\Gamma$ a skew-gentle algebra given
by a triple $(Q,\mathrm{Sp},I)$. By \cite{CL15}, $\Gamma$ is singularly
equivalent to the gentle algebra obtained from $(Q,I)$, without the special
loops. Hence $\operatorname{gl.dim}\Gamma<\infty$ if and only if $(Q,I)$ has
no oriented cycle all of whose consecutive compositions lie in $I$.
\end{remark}

\begin{problem}\label{prob:skewgentlefuture}
Express the finiteness criterion of Remark~\ref{rem:skewgentlefinite}, and the
exact value of the global dimension, in terms of the orbifold dissection of a
skew-gentle algebra.
\end{problem}

Every gentle algebra is skew-gentle, with $\mathrm{Sp}=\varnothing$. Skew-gentle
algebras are finite-dimensional, and they are particular cases of the clannish
algebras of Crawley-Boevey \cite{CB89}. If $\operatorname{char}\kappa\ne2$, a
skew-gentle algebra $\Gamma$ is Morita equivalent to a skew group algebra
$\widetilde\Lambda\ast\mathbb Z_2$ of a gentle algebra $\widetilde\Lambda$, and
this description leads to geometric models on orbifold surfaces \cite{AB22}.
Since $2$ is invertible in $\kappa$, it follows from \cite{RR85} that
\[
\gldim\Gamma=\gldim\widetilde\Lambda
\quad\text{and}\quad
\findim\Gamma=\findim\widetilde\Lambda .
\]

\subsection{The position of pinched gentle algebras}\label{subsec:position}

\begin{proposition}\label{prop:position}
Let $\Lambda$ be a pinched gentle algebra with $Q_0^p\ne\varnothing$. Then
$\Lambda$ is infinite-dimensional. In particular, it is not isomorphic to a
gentle, skew-gentle or finite-dimensional special biserial algebra.
\end{proposition}

\begin{proof}
The elements $e_v,\gamma_v,\gamma_v^2,\dots$ are linearly independent for
$v\in Q_0^p$. This follows from Theorem~\ref{thm:infinite} under the standing
assumptions.
\end{proof}

\begin{remark}\label{rem:summarytable}
Since $Q_0^p\neq\varnothing$, $\Lambda$ is infinite-dimensional. Hence it is
neither a finite-dimensional special biserial nor a skew-gentle algebra. For
cycles of length one it also fails to be biserial with respect to the
arrow-ideal radical (Proposition~\ref{prop:notbiserial}), and it has infinitely
many simple modules.
\end{remark}
\begin{table}[ht]
\centering
\begin{tabular}{|l|c|c|}
\hline
Class & Finite-dimensional & Contains all gentle algebras\\
\hline
Gentle, string, special biserial, biserial & Yes & Yes\\
Skew-gentle & Yes & Yes\\
Pinched gentle with $Q_0^p\neq\varnothing$ & No & No\\
\hline
\end{tabular}
\caption{Comparison of classes of algebras.}\label{tab:classes}
\end{table}
\begin{remark}\label{rem:findimcomparison}
The finitistic dimension conjecture concerns finite-dimensional algebras. Under
our standing assumptions, the infinite-dimensional algebra $\Lambda$ also has
finite finitistic dimension (Theorem~\ref{thm:findim}).
\end{remark}

Although they are infinite-dimensional, the algebras considered in this paper
have homological dimensions controlled by the combinatorics of $\Lambda^g$:
see Theorems~\ref{thm:gldim} and~\ref{thm:findim}. In particular, their
finitistic dimension is finite even if their global dimension is infinite. When
all pinched cycles have length one and both arrows $\alpha_v,\beta_v$ exist,
Theorem~\ref{thm:splitting} shows that $\Lambda$ has the same global dimension
as the locally gentle algebra $\Lambda'$.

\begin{example}\label{ex:pinchedoutside}
The pinched cylinder of Example~\ref{ex:pinchedcylinder} is
infinite-dimensional, so it is not covered by the results on finite-dimensional
algebras recalled above. By Theorems~\ref{thm:gldim} and~\ref{thm:findim}, its
global and finitistic dimensions are both equal to $2$.
\end{example}

\section{Examples}\label{sec:examples}

We illustrate the main results with four examples. Recall that for a pinched
cycle of length one at $v$, $T_v^\lambda$ denotes the one-dimensional module at
$v$ on which $\gamma_v$ acts by $\lambda$.

\subsection{The pinched cylinder}\label{subsec:pinchedcylinder}

\begin{example}\label{ex:cylindercomputations}
Let $\Lambda$ be the algebra of Example~\ref{ex:pinchedcylinder}, with arrows
$\alpha\colon2\to1$, $\beta\colon3\to1$, a loop $\gamma$ at $1$, and relations
$\alpha\gamma=\alpha$, $\beta\gamma=-\beta$.

We have $\pd_\Lambda T_1^0=1$ and $\pd_\Lambda S_2=\pd_\Lambda S_3=2$.
Moreover, $\gldim\Lambda=\findim\Lambda=2$. Here is the explanation: there are exact sequences
\[
0\to P_1\xrightarrow{\gamma\cdot}P_1\to T_1^0\to0,
\]
\[
0\to P_1\xrightarrow{(\gamma-e_1)\cdot}P_1\xrightarrow{\alpha\cdot}P_2\to S_2\to0,
\]
\[
0\to P_1\xrightarrow{(\gamma+e_1)\cdot}P_1\xrightarrow{\beta\cdot}P_3\to S_3\to0.
\]
By Lemma~\ref{lem:simples}, $\pd_\Lambda T_1^0=1$, and by
Proposition~\ref{prop:pdsimple}, $\pd_\Lambda S_2=\pd_\Lambda S_3=2$. The values
of $\gldim\Lambda$ and $\findim\Lambda$ follow from
Theorems~\ref{thm:gldim} and~\ref{thm:findim}.
\end{example}

\begin{remark}\label{rem:cylinderremark}
In Example~\ref{ex:cylindercomputations} the pinched vertex $1$ is the end of
the relation paths $\alpha$ and $\beta$, each of length
$d=\operatorname{gl.dim}\Lambda^g=1$. Equivalently, it is reached from the
vertices $2$ and $3$, whose simple modules have projective dimension $d$ over
$\Lambda^g$. This is the smallest instance of the equality
$\operatorname{gl.dim}\Lambda=d+1$ of Theorem~\ref{thm:gldim}.
\end{remark}

\subsection{A single loop}\label{subsec:isolatedloop}

\begin{example}\label{ex:isolatedcomputations}
Let $Q$ consist of one vertex $1$ and one loop $\gamma$, without relations.


\begin{figure}[ht]
\centering
\begin{tikzcd}
1 \arrow[loop right, "\gamma"]
\end{tikzcd}
\caption{The quiver of Example~\ref{ex:isolatedcomputations}.}
\label{fig:isolatedloop}
\end{figure}

We have $\Lambda\cong\kappa[\gamma]$ and $\gldim\Lambda=\findim\Lambda=1$. Here is the explanation: the isomorphism is clear, and $\kappa[\gamma]$ is a principal ideal domain which
is not a field. This agrees with Theorems~\ref{thm:gldim}
and~\ref{thm:findim}, since here $d=0$ and $A_0=\varnothing$.
\end{example}

\subsection{Two pinched loops}\label{subsec:twoloops}

\begin{example}\label{ex:twoloopscomputations}
Let $\Lambda^g$ be the path algebra of
\[
2\xrightarrow{\ \alpha\ }1\xleftarrow{\ \beta\ }3
\xrightarrow{\ \delta\ }4\xleftarrow{\ \eta\ }5 .
\]
Attach loops $\gamma_1$ at $1$ and $\gamma_4$ at $4$ with
\[
\alpha\gamma_1=\alpha,\quad\beta\gamma_1=-\beta,\quad
\delta\gamma_4=\delta,\quad\eta\gamma_4=-\eta .
\]

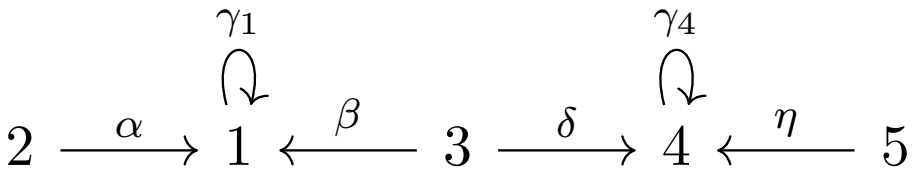
\begin{figure}[ht]
\centering
\begin{tikzcd}
2 \arrow[r, "\alpha"]
& 1 \arrow[loop above, "\gamma_1"]
& 3 \arrow[l, "\beta"'] \arrow[r, "\delta"]
& 4 \arrow[loop above, "\gamma_4"]
& 5 \arrow[l, "\eta"']
\end{tikzcd}
\caption{The quiver of Example~\ref{ex:twoloopscomputations}.}
\label{fig:twoloops}
\end{figure}

We have $\pd_\Lambda S_2=\pd_\Lambda S_3=\pd_\Lambda S_5=2$ and
$\pd_\Lambda T_1^0=\pd_\Lambda T_4^0=1$. Moreover,
$\gldim\Lambda=\findim\Lambda=2$. Here is the explanation: each of $\alpha,\beta,\delta,\eta$ is a maximal path of relations of length one
ending at a pinched vertex. Thus $n_a=\tau_a=1$ for every arrow $a$ of
$\Lambda^g$. Now apply Proposition~\ref{prop:pdsimple},
Lemma~\ref{lem:simples} and Theorems~\ref{thm:gldim} and~\ref{thm:findim}.
\end{example}

\begin{example}[Two pinched vertices, only one on a longest relation path]
\label{ex:twoloopsrelation}
Let $Q$ have vertices $1,2,3,4$, arrows $f\colon1\to4$, $g\colon4\to2$,
$h\colon4\to3$, and loops $\gamma_2,\gamma_3$ at $2,3$. Let
\[
\Lambda=\kappa Q/\langle fh,\ g\gamma_2-g,\ h\gamma_3-h\rangle .
\]
Here $\Lambda^g$ is given by $f,g,h$ with $fh=0$, and
$\operatorname{gl.dim}\Lambda^g=2$. The indecomposable projectives have bases
\[
P_1:\{e_1,f,fg\},\quad P_4:\{e_4,g,h\},\quad
P_2=\kappa[\gamma_2],\quad P_3=\kappa[\gamma_3].
\]
There are exact sequences
\[
0\to P_3\xrightarrow{(\gamma_3-e_3)\cdot}P_3\xrightarrow{h\cdot}P_4
\xrightarrow{f\cdot}P_1\to S_1\to0
\]
and
\[
0\to P_2\oplus P_3\to P_2\oplus P_3\to P_4\to S_4\to0 .
\]
The kernel of $P_1\to S_1$ is $f\Lambda\cong P_4/h\Lambda$, where
$h\Lambda$ is one-dimensional with $\gamma_3$ acting by $1$, hence not
projective. Therefore $\operatorname{pd}S_1=3$,
$\operatorname{pd}S_4=2$ and $\operatorname{pd}S_2=\operatorname{pd}S_3=1$.
By Theorems~\ref{thm:gldim} and~\ref{thm:findim},
\[
\operatorname{gl.dim}\Lambda=\operatorname{fin.dim}\Lambda=3
=\operatorname{gl.dim}\Lambda^g+1 .
\]
\end{example}

\begin{remark}\label{rem:twoloopscomparison}
The number of pinched vertices does not determine the increase of the global
dimension. Under Hypothesis~A, no arrow of $\Lambda^g$ starts at a pinched
vertex, so a relation path can meet a pinched vertex only at its end. Thus
pinched vertices cannot contribute successively along one relation path, and
the increase is at most one however many pinched vertices there are.
\end{remark}

\subsection{A pinched cycle of length two}\label{subsec:longcycle}

\begin{example}\label{ex:longcyclecomputation}
Consider the algebra of Example~\ref{ex:longcycle}, where
$\operatorname{char}\kappa\ne2$. Here $a\Lambda=\kappa a$ is a simple module over
the algebra of the pinched cycle, so $\pd_\Lambda a\Lambda=1$. The exact
sequences
\[
0\to a\Lambda\to P_w\to c\Lambda\to0,\qquad
0\to c\Lambda\to P_u\to S_u\to0
\]
and Lemma~\ref{lem:arrowpd} give $\pd_\Lambda c\Lambda=2$ and
$\pd_\Lambda S_u=3$. Moreover $A_0=\{c\}$, $n_c=2$ and $\tau_c=1$, so
$\gldim\Lambda=\findim\Lambda=3$.
\end{example}

\section{Open problems}\label{sec:future}
Under Hypothesis~A, the global and finitistic dimensions are completely
determined by Theorems~\ref{thm:gldim} and~\ref{thm:findim}. In particular,
$\operatorname{gl.dim}\Lambda<\infty$ if and only if
$d=\operatorname{gl.dim}\Lambda^g<\infty$, in which case
$\operatorname{gl.dim}\Lambda\le d+1$, for any number of pinched vertices.
The questions below concern what lies outside this setting.

\subsection{Outgoing arrows at pinched vertices}

Our main results assume Hypothesis~A. For cycles of length one, the simple module
at a pinched vertex can still be treated without it.

\begin{proposition}\label{prop:withoutA}
Let $\Lambda$ be a pinched gentle algebra whose pinched cycles have length one,
not necessarily satisfying Hypothesis~A, and let $v\in Q_0^p$. Let $S_v$ be the
one-dimensional module at $v$ on which all arrows act by zero. Then
$\pd_\Lambda S_v=1$.
\end{proposition}

\begin{proof}
Consider the rewriting rules given by the paths in $\rho^q$, which are replaced
by zero, together with
\[
\gamma_w\alpha_w^+\to\alpha_w^+,\quad \gamma_w\beta_w^+\to-\beta_w^+,\quad
\alpha_w^-\gamma_w\to\alpha_w^-,\quad \beta_w^-\gamma_w\to-\beta_w^-.
\]
All ambiguities are resolvable, by the conditions in
Definition~\ref{def:pinched}. By Bergman's diamond lemma, $e_v\Lambda$ therefore
has a basis consisting of $e_v$, the powers $\gamma_v^m$ with $m\ge1$, and the
non-zero paths of $\Lambda^g$ of positive length starting at $v$. It follows that
\[
0\to e_v\Lambda\xrightarrow{\ \gamma_v\cdot\ }e_v\Lambda\to S_v\to0
\]
is exact, so $\pd_\Lambda S_v\le1$. If $S_v$ were projective, there would be an
element $z\in e_v\Lambda$, with coefficient $1$ at $e_v$, such that
$z\gamma_v=0$. This is impossible, since the coefficient of $\gamma_v$ in
$z\gamma_v$ is then $1$.
\end{proof}

\begin{problem}\label{prob:hypA}
Determine the global and finitistic dimensions of pinched gentle algebras which
do not satisfy Hypothesis~A.
\end{problem}

\subsection{Longer pinched cycles}

\begin{problem}\label{prob:chartwo}
Study the homological dimensions of pinched gentle algebras with pinched cycles
of length at least two when $\operatorname{char}\kappa=2$.
\end{problem}

\begin{problem}\label{prob:surface}
Give a description of the global and finitistic dimensions in terms of surfaces
with conical singularities when some pinched cycle has length at least two.
\end{problem}

\subsection{Further questions}

\begin{remark}\label{rem:derived}
Finiteness of the global dimension is invariant under derived equivalence of
rings \cite{Ric89}. Hence, by Theorem~\ref{thm:gldim}, if two pinched gentle
algebras $\Lambda_1,\Lambda_2$ satisfying the standing assumptions are derived
equivalent, then \(\operatorname{gl.dim}\Lambda_1^g<\infty\) if and only if
\(\operatorname{gl.dim}\Lambda_2^g<\infty\). The exact values need not be
preserved, as already happens for gentle algebras.
\end{remark}

\begin{question}\label{quest:derived}
How much can the global dimension vary within a derived equivalence class of
pinched gentle algebras, and can this variation be read from the surface model?
\end{question}


\begin{question}\label{quest:recollement}
Can the recollements of \cite{Bod26} be used to give another proof of
Theorem~\ref{thm:gldim}?
\end{question}

\vspace{1.0 em}
\section*{Acknowledgements}

The author gratefully acknowledges the Centro Marplatense de Investigaciones
Matem\'aticas (CEMIM) at Universidad Nacional de Mar del Plata (UNMDP), and especially Prof.~Sonia Trepode, for
stimulating and generous discussions on homological aspects of the
representation theory of algebras, which have greatly enriched this work.
The author is also grateful for the support of the ANPCyT project
PICT 2021-01154, ``Dimer Models, $\tau$-tilting Theory, Trivial Extensions and
Brauer Configurations'', at FCEyN, UNMDP.


\newpage
\begin{thebibliography}{99}

\bibitem[AB22]{AB22}
C.~Amiot and T.~Br\"ustle,
Derived equivalences between skew-gentle algebras using orbifolds,
\emph{Doc. Math.} \textbf{27} (2022), 933--982.


\bibitem[Aus55]{Aus55}
M.~Auslander, On the dimension of modules and algebras. III. Global dimension,
\emph{Nagoya Math. J.} \textbf{9} (1955), 67--77.

\bibitem[BCS21]{BCS21}
K.~Baur and R.~Coelho Sim\~oes,
A geometric model for the module category of a gentle algebra,
\emph{Int. Math. Res. Not. IMRN} \textbf{2021}, no.~15, 11357--11392.


\bibitem[Bod26]{Bod26}
P.~Bodin,
\emph{Derived categories, surfaces and localization},
Ph.D. thesis, Universit\'e Paris-Saclay and Universit\'e de Sherbrooke, 2026.


\bibitem[CB89]{CB89}
W.~W. Crawley-Boevey,
Functorial filtrations II: clans and the Gelfand problem,
\emph{J. London Math. Soc. (2)} \textbf{40} (1989), 9--30.

\bibitem[CL15]{CL15} X.-W.~Chen and M.~Lu, Singularity categories of
skewed-gentle algebras, \emph{Colloq. Math.} \textbf{141} (2015), 183--198.

\bibitem[GdlP99]{GdlP99}
Ch.~Gei{\ss} and J.~A. de la Pe\~na,
Auslander--Reiten components for clans,
\emph{Bol. Soc. Mat. Mexicana (3)} \textbf{5} (1999), 307--326.


\bibitem[HKK17]{HKK17}
F.~Haiden, L.~Katzarkov, and M.~Kontsevich,
Flat surfaces and stability conditions,
\emph{Publ. Math. Inst. Hautes \'Etudes Sci.} \textbf{126} (2017), 247--318.


\bibitem[LP20]{LP20}
Y.~Lekili and A.~Polishchuk,
Derived equivalences of gentle algebras via Fukaya categories,
\emph{Math. Ann.} \textbf{376} (2020), no.~1--2, 187--225.

\bibitem[OPS25]{OPS25}
S.~Opper, P.-G.~Plamondon, and S.~Schroll,
A geometric model for the derived category of gentle algebras,
preprint, arXiv:1801.09659.

\bibitem[PPP19]{PPP19}
Y.~Palu, V.~Pilaud, and P.-G.~Plamondon,
Non-kissing and non-crossing complexes for locally gentle algebras,
\emph{J. Comb. Algebra} \textbf{3} (2019), no.~4, 401--438.

\bibitem[Rei03]{Reiner}
I.~Reiner,
\emph{Maximal Orders},
London Math. Soc. Monogr. (N.S.) \textbf{28},
Oxford Univ. Press, Oxford, 2003.

\bibitem[Ric89]{Ric89} J.~Rickard, Morita theory for derived categories,
\emph{J. London Math. Soc. (2)} \textbf{39} (1989), 436--456.

\bibitem[RR85]{RR85}
I.~Reiten and Ch.~Riedtmann,
Skew group algebras in the representation theory of Artin algebras,
\emph{J. Algebra} \textbf{92} (1985), no.~1, 224--282.

\bibitem[Sar26]{PapI}
S.~Sardar,
Syzygy-quiver formulas and finitistic dimensions of special biserial algebras, preprint, https://arxiv.org/abs/2610.39672.




\end{thebibliography}
\end{document}